\documentclass[final]{siamart251216}
\usepackage{graphicx,color} 
\usepackage{amssymb, amsmath, amsbsy,mathtools}
\usepackage{amsmath,amsfonts,dsfont,bm,mathrsfs}
\usepackage{hyperref}
\usepackage[normalem]{ulem}
\theoremstyle{plain}
\newtheorem{remark}[theorem]{Remark}
\numberwithin{equation}{section}
\usepackage{setspace}
\usepackage{import}
\usepackage{siunitx}
\usepackage{diagbox}
\usepackage{pgfplots}
\usepackage{pgfplotstable}
\pgfplotsset{compat=1.18}

\usepackage[subpreambles=true]{standalone}
\usepackage{tikz}
\usetikzlibrary{arrows.meta, positioning}
\definecolor{blueRGB}{rgb}{0,0.4470,0.7410}
\definecolor{redRGB}{rgb}{0.8500,0.3250,0.0980}
\definecolor{orangeRGB}{rgb}{0.9290,0.6940,0.1250}
\definecolor{violetRGB}{rgb}{0.4940,0.1840,0.5560}
\definecolor{greenRGB}{rgb}{0.4660,0.6740,0.1880}
\definecolor{cyanRGB}{rgb}{0.3010,0.7450,0.9330}
\definecolor{magentaRGB}{rgb}{0.6350,0.0780,0.1840}
\definecolor{goldRGB}{rgb}{0.9800,0.7840,0.0310}
\definecolor{blackRGB}{rgb}{0,0,0}
\newcommand{\Asterisk}[1]{(0:#1) -- (180:#1) (45:#1) -- (225:#1) (90:#1) -- (270:#1) (135:#1) -- (315:#1)}
\DeclareRobustCommand{\bAsterisk}{%
\begin{tikzpicture}[baseline=-0.5ex,line width=2pt]
\draw \Asterisk{0.6ex};
\end{tikzpicture}%
}
\newcommand{\Cross}[1]{(45:#1) -- (225:#1) (315:#1) -- (135:#1)}
\DeclareRobustCommand{\bCross}{%
  \begin{tikzpicture}[baseline=-0.5ex,line width=2pt]
    \draw \Cross{0.6ex};
  \end{tikzpicture}%
}
\newcommand{\Circ}[1]{(0,0) circle[radius=#1]}
\DeclareRobustCommand{\bCirc}{%
  \begin{tikzpicture}[baseline=-0.5ex,line width=2pt]
    \draw \Circ{0.6ex};
  \end{tikzpicture}%
}

\DeclareRobustCommand{\bPlus}{%
  \begin{tikzpicture}[baseline=-0.5ex,line width=2pt]
    \draw \Cross{0.6ex};
  \end{tikzpicture}%
}
\newcommand{\Square}[1]{(-#1,-#1) rectangle (#1,#1)}
\DeclareRobustCommand{\bSquare}{%
  \begin{tikzpicture}[baseline=-0.5ex,line width=2pt]
    \draw \Square{0.6ex};
  \end{tikzpicture}%
}
\newcommand{\DotDot}[1]{(0,0) circle[radius=#1]}
\DeclareRobustCommand{\bDotDot}{%
  \begin{tikzpicture}[baseline=-0.5ex,line width=2pt]
    \fill \DotDot{0.45ex};
  \end{tikzpicture}%
}

\newcommand{\N}{\mathbb{N}}

\newcommand{\R}{\mathbb{R}}
\newcommand{\bs}[1]{\boldsymbol #1}

\newcommand{\per}{\operatorname{per}}
\renewcommand{\div}{\operatorname{div}}
\DeclareRobustCommand{\legendentry}[4]{% #1 color, #2 dash style, #3 marker symbol or {}, #4 marker scale
\begin{tikzpicture}[baseline=-0.5ex]
  \draw[#1,#2,line width=1.5pt] (0,0) -- (0.8em,0);
  \ifblank{#3}{}{%
    \node[inner sep=1pt] at (1.1em,0) {\textcolor{#1}{\scalebox{#4}{#3}}};
    \draw[#1,#2,line width=1.5pt] (1.4em,0) -- (2.2em,0);
  }
  \ifblank{#3}{\draw[#1,#2,line width=1.5pt] (0.8em,0) -- (2.2em,0);}{}
\end{tikzpicture}}

\newcommand{\tensMatOp}{%
\,\,
\begin{tikzpicture}[baseline=(char.south)]%
\node[inner sep=1.5pt] (char) {};
\begin{scope}[scale=0.15,shift={(0,0.2)}]
\def\dotradius{0.2cm}
\coordinate (dot1) at (0, 0.5);
\coordinate (dot2) at (0, -0.5);
\coordinate (dot3) at (0, 0);%(0.3, 0);
\fill (dot1) circle (\dotradius);
\fill (dot2) circle (\dotradius);
\fill (dot3) circle (\dotradius);
\end{scope}
\end{tikzpicture}
\,\,}
\newcommand{\dInt}{\,\mathrm{d}}
\newcommand{\vTest}{\bs{v}}
\newcommand{\HPnorm}[1]{\big[H_{\operatorname{per}}^1( #1 )\big]^d}

\DeclareFontFamily{U}{frcmath}{}
\DeclareFontShape{U}{frcmath}{m}{n}{<-> s*[0.7] frcr10}{}
\DeclareFontShape{U}{frcmath}{m}{sl}{<-> s*[0.7] frcsl10}{}
\DeclareMathAlphabet{\mathfrc}{U}{frcmath}{m}{sl}

\makeatletter
\newcommand{\frcTail}{%
\@ifnextchar={\,}{%
\@ifnextchar+{\,}{%
\@ifnextchar-{\,}{%
\@ifnextchar){\,}{%
\@ifnextchar({\,}{%
\@ifnextchar\){\,}{}}}}}}}
\makeatother
\headers{Perturbation approach for stochastic homogenization}
{M.~Fallahpour and H.~Harbrecht}

\title{The shape perturbation approach 
for microscopic geometrical random variations in the stochastic 
homogenization of elastic materials}
\author{Merlin Fallahpour\thanks{Departement f\"ur 
Mathematik und Informatik, Universit\"at Basel, 
Spiegelgasse 1, 4051 Basel, Switzerland
\email{\{merlin.fallahpour,helmut.harbrecht\}@unibas.ch}}
\and Helmut Harbrecht\footnotemark[1]
}

\begin{document}
\maketitle

\begin{abstract}
We are concerned with the quantification of
shape uncertainty in the microstructure of 
composite materials. We consider a porous 
material, where the individual holes are 
randomly perturbed but the underlying statistics 
is periodic. We linearize the effective tensor 
with respect to the random shape variation 
on the unit cell by means of a second order 
shape Taylor expansion to obtain problems that 
can be solved by deterministic homogenization. 
By considering clusters of cells we obtain more 
accurate approximations to the stochastic homogenization 
problem under consideration, although the numerical 
computations can be performed mainly on the unit 
cell. Numerical results confirm that this approach 
provides very accurate approximations without 
requiring a high computational cost. Indeed, the 
linearized effective tensor approximates the expectation
and the variance of the true effective tensor with high 
accuracy, even for larger values of the perturbation 
parameter.
\end{abstract}


%======================================================
\section{Introduction}
%======================================================
Stochastic homogenization studies how equations with 
random, rapidly varying coefficients behave at large 
scales. It asks when a complex microscopic medium -- such 
as a composite material with randomly distributed inclusions 
or a randomly perturbed scaffold structure -- can be approximated 
by a simpler macroscopic model with deterministic effective 
coefficients. The analysis typically relies on assumptions 
such as stationarity and ergodicity, which formalize that 
the random medium has consistent statistical properties 
across space and that spatial averages reflect ensemble 
averages, see \cite{GO1,GO2,GO3,KO,PV} for example.

Throughout this article, we focus on an elastic material 
that obeys the elliptic equation
\[
-\div\bigg(\bs{A}\bigg(\frac{\bs{x}}{\alpha},\omega\bigg) \tensMatOp
\nabla \bs{u}_{\alpha}(\bs{x})\bigg) = \bs{f}(\bs{x}),
\]
where $\bs{A}$ is a random tensor of the elastic 
material properties, $\omega$ represents a realization 
of the randomness, and $\alpha$ is the microscopic scale. 
In case of the random field being stationary, the solutions 
$\bs{u}_{\alpha}$ converge for $\alpha\to 0$ to the solution 
of the effective equation
\begin{equation}\label{eq:homogenized}
%===================================================
-\div\big(\bs{A}^{\ast}\tensMatOp \nabla\bs{u}(\bs{x})\big) = \bs{f}(\bs{x})
\end{equation}
with a deterministic material tensor $\bs{A}^{\ast}$, capturing 
the large-scale response of the medium. The material tensor 
$\bs{A}^{\ast}$ is called {\it effective material tensor}.

In standard, deterministic homogenization, the effective 
material tensor $\bs{A}^{\ast}$ is given by an integral over 
the periodic microscopic cell $Y$ in accordance with
\begin{equation}\label{eq:coefficient}
%=================================================
a_{ijkl}^{\ast} = \int_Y \big(\bs{A}(\bs{y}) \tensMatOp
\nabla \bs{\phi}_{il}(\bs{y})\big) 
: \nabla \bs{\phi}_{jk}(\bs{y}) \dInt\bs{y},
\quad i,j,k,l\in\{1,\dots,d\},
\end{equation}
where $\{\bs{\phi}_{il}\}_{i,l=1}^d$ are the {\it cell functions}.
In contrast, in stochastic homogenization, the effective material 
tensor $\bs{A}^{\ast}$ is obtained as the limit $T\to\infty$ of the 
spatial average of clusters $Y_T$ containing $T^d$ microscopic 
cells:
\begin{equation}\label{eq:tiling}
%===========================================
 \frac{1}{T^d}\int_{Y_T} \big( \bs{A}(\bs{y},\omega) \tensMatOp
\nabla \bs{\phi}_{il}(\bs{y},\omega)\big) 
: \nabla \bs{\phi}_{jk}(\bs{y},\omega) \dInt\bs{y}
\quad\overset{T\to\infty}{\longrightarrow}\quad a_{ijkl}^{\ast}.
\end{equation}
Since the limit cannot be reached in numerical computations,
one fixes $T$ as large as possible in practice and computes the 
sample average of sufficiently many realizations to approximate the
effective material tensor. The approximation error of this 
approach consists therefore of two contributions -- a model 
error caused by using a finite $T$ and a sampling error for
the approximation of the expectation.

In order to derive a less costly method, we follow in this 
article a different approach. We assume that the elastic 
properties in a microscopic cell $Y = Y(\omega)$ are described 
by two elasticity tensors, \(\bs{A}_1\) for the material 
outside of the inclusion \(D = D(\omega)\) in the 
microstructure and \(\bs{A}_2\) for the material inside 
of the inclusion, i.e., the elastic tensor of the material is
\begin{equation} \label{eq:compMatRand}
%==========================================
\bs{A}(\bs{y},\omega) = \bs{A}_1(\bs{y}) + \big(\bs{A}_2(\bs{y}) 
- \bs{A}_1(\bs{y})\big) \mathds{1}_{D(\omega)}(\bs{y}).
\end{equation}
Since the effective material coefficient \eqref{eq:coefficient}
is given by a shape functional, we can use shape optimization
techniques to linearize the effective material tensor with respect 
to the shape $D(\omega)$ of the inclusion around a nominal inclusion 
$D_{\operatorname{ref}}$. This idea is not new, see e.g.\
\cite{KK00,SAO13,WTA18,ZGPKU16}, but to the best of the authors' 
knowledge, so far only finite difference approximations of the 
shape derivatives have been applied which are neither very 
accurate nor computationally efficient. In addition, we also
consider the situation of clusters $Y_T$, which further 
improves the accuracy of the perturbation approach.

Typically, shape optimization is used to find the optimal shape 
of an object that satisfies certain imposed constraints. Examples 
and applications thereof can be found in \cite{DZ11,HP,SZ92} and
the references therein. We apply here shape calculus to linearize 
the effective tensor in order to treat the randomness as proposed 
in \cite{DHP,H}. This approach is known as shape perturbation 
approach and applies to small perturbations of the periodic 
pattern, provided that the mean and the covariance of the random 
perturbation field are also periodic. The expansion of the effective 
material tensor is highly accurate by employing a second order 
shape Taylor expansion, although the linearization introduces 
some model error with respect to the size of the random perturbation.
Especially, the specific random distribution under consideration 
does not appear in the error estimates. As we will see, the 
proposed method is computationally cheap as we only have to 
deal with deterministic problems.

The rest of this article is structured as follows.
Section~\ref{sct:deterministic} is dedicated to the deterministic
setting. We state the underlying equations and derive the 
first and second order shape derivatives of the effective
material tensor. Having these at hand, we can present the
main result of this section which is the second order shape 
Taylor expansion of the effective material tensor. 
Section~\ref{sec:randomness} is then concerned with 
random inclusions. We derive asymptotic expansions of
the expected effective material tensor and of its variance. 
The implementation and numerical validation in two spatial 
dimensions is then the topic of Section~\ref{sec:implementation}.
Clusters of $T^d$ cells are studied in Section~\ref{sec:tiling}.
Their use amounts to an improvement of the asymptotic expansions 
of the expectation and the variance of the effective material 
tensor. Finally, we draw conclusions of our study in 
Section~\ref{sct:conclusion}.

%======================================================
\section{Shape calculus for composite materials}
\label{sct:deterministic}
%======================================================
In this section, we focus on the deterministic 
homogenization problem and the related shape 
calculus. We refer to \cite{DZ11,HP,SZ92} for 
shape calculus in general, and to \cite{AGP,DZ,HP} 
for shape calculus in a context similar to ours.

%======================================================
\subsection{Notation}
%======================================================
Throughout this article, we will denote scalars and 
vectors by regular and bold lowercase letters, matrices 
and fourth-order tensors by regular and bold uppercase 
letters, respectively. We denote the standard Frobenius 
product between two matrices \(B,C\in\R^{d\times d}\)
and the product between a fourth-order tensor \(\bs{A}
\in\R^{d\times d\times d\times d}\) and a matrix 
$B\in\R^{d\times d}$ as in
\[
B : C = \sum_{i,j=1}^{d} b_{ij} c_{ij}
\quad\text{and}\quad
\bs{A}\tensMatOp B = \sum_{i,j,k,l=1}^d 
a_{ijkl} b_{jk} (\bs{e}_i \otimes \bs{e}_l),
\]
where the vectors \(\lbrace\bs{e}_i\rbrace_{i=1}^d\) are 
the canonical orthonormal basis of \(\R^d\).

Moreover, in order to avoid the repeated use of generic but 
unspecified constants, by $C \lesssim D$ we mean that $C$ can be
bounded by a multiple of $D$, independently of parameters which $C$
and $D$ may depend on. Obviously, $C \gtrsim D$ is defined as
$D \lesssim C$, and $C \sim D$ as $C \lesssim D$ and $C \gtrsim D$.

%======================================================
\subsection{Composite materials -- deterministic setting}
\begin{figure}[ht]
\centering
\begin{tikzpicture}[scale=1]
\begin{scope}[shift={(5,0)},scale=0.4]
\squareWInt{0}{0}{black}
\node at (-0.7,8.1) {\(Y\)};
\node at (4.6,4.8) {\(D\)};
%\node at (4.1,3.0) {\(\partial{D}\)};
\end{scope}
%\node at (8.77,3.58) {\(D\)};
\begin{scope}[shift={(-5,0)}]
\clip[draw] (7,2) circle (2);
\patternMaterial{3,0}{16,5}{0.4}
\draw [line width=2mm,gray!90] (7,2) circle (2);
\end{scope}
\draw [line width=1pt, black] (9,0) -- (9,4) -- (5,4) -- (3,2.4) -- (2.6,2.4)  -- (2.6,2.0) -- (3,2.0) -- (3,2.4) -- (3,2.0) -- (5,0) -- (5,4) -- (5,0) -- cycle;
\draw [stealth-stealth](9.5,0) -- (9.5,4);
\node at (9.9,2) {\(\alpha\)};
\end{tikzpicture}
\caption{Schematic of the composite material and a cell 
of the periodically repeating pattern in its microstructure.}
\label{fig:interface}
\end{figure}
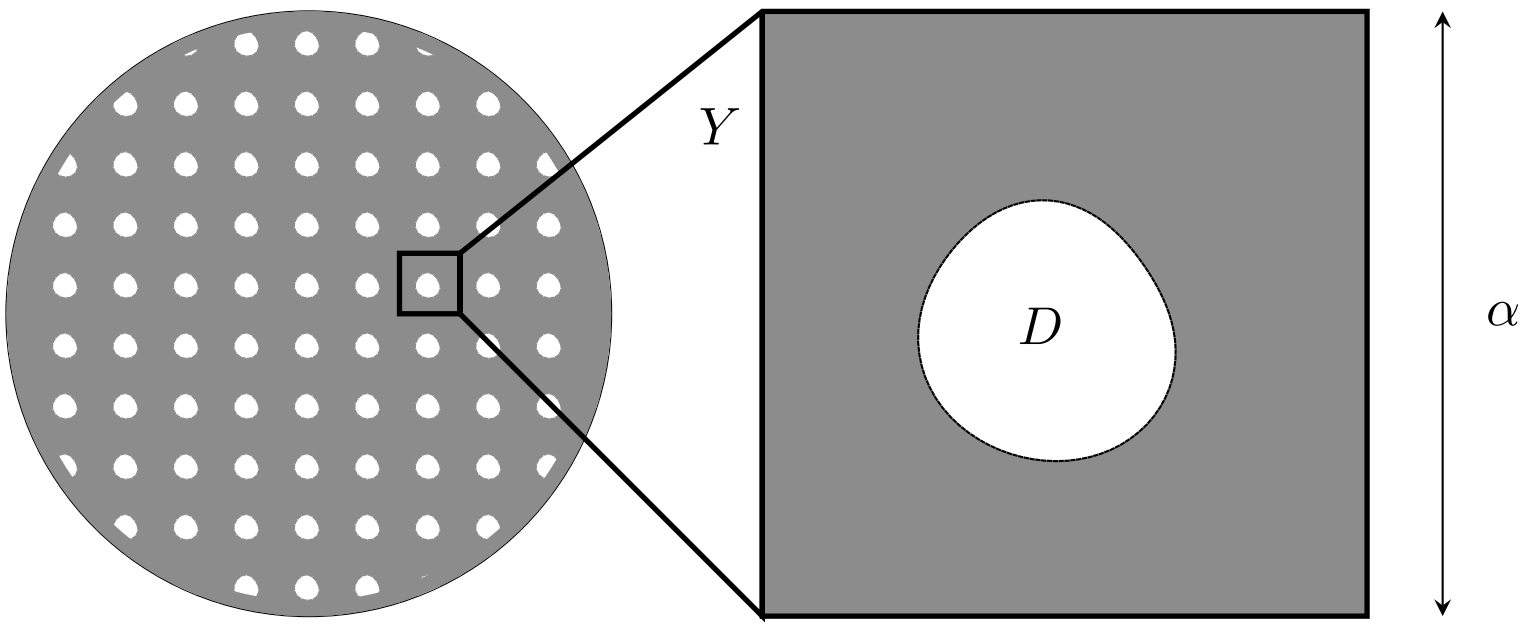

%======================================================
Consider a two-com\-po\-site material, which is built in its microstructure 
by a periodically repeating pattern, induced by the microscopic cell \(Y\)
of the composite material, as shown in Figure \ref{fig:interface}. Inside 
the microscopic cell \(Y\), the elastic properties are described by two 
elasticity tensors, \(\bs{A}_1\) for the material outside of the inclusion 
\(D\) in the microstructure and \(\bs{A}_2\) for the material inside 
of the inclusion, i.e., the elastic tensor of the material is
\begin{equation} \label{eq:compMat}
%======================================
\bs{A}(\bs{y}) = \bs{A}_1(\bs{y}) + \big(\bs{A}_2(\bs{y}) 
- \bs{A}_1(\bs{y})\big) \mathds{1}_{D}(\bs{y}).
\end{equation}
By the process of homogenization, an {\it effective tensor} 
\(\bs{A}^{\ast}\) is found, which describes the (macroscopoic) 
elastic properties of the composite material, when the side 
length of the cell \(Y\) is taken to the limit \(\alpha\to0\), 
compare \cite{A,CP,T} for example. Thus, the solution 
$\bs{u}_{\alpha}$ of the equation
\[
-\div\left(\bs{A}\left(\frac{\bs{x}}{\alpha}\right) \tensMatOp
\nabla \bs{u}_{\alpha}(\bs{x})\right) = \bs{f}(\bs{x})
\]
can be approximated for $0<\alpha\ll1$ by the solution $\bs{u}$ 
of the {\it homogenized equation} \eqref{eq:homogenized}.

Let $[H_{\per}^1(Y)]^d$ denote the space of $Y$-periodic 
vector-valued functions whose components are in $H^1(Y)$.
Then, for the homogenization procedure, we will use the 
cell functions \(\bs{\phi}_{ij}\) given by
\begin{equation} \label{eq:defCellPhi}
%=======================================================
\bs{\phi}_{ij} = \bs{y}_{ij} + \bs{w}_{ij}, 
\quad \nabla\bs{\phi}_{ij} = \bs{e}_{ij} + \nabla\bs{w}_{ij}.
\end{equation}
Herein, the column vector $\bs{y}_{ij}$ has the entries $0$ 
except for the entry $y_j$ in the $i$-th position. Moreover,
the functions $\bs{w}_{ij}\in [H_{\per}^1(Y)]^n$ such that
$( \bs{w}_{ij} , \mathds{1} )_{[L^2(Y)]^n} = 0$ solve the
so-called {\it cell problems} 
\begin{equation} \label{eq:cellprobY}
%=======================================================
\div\Big( \bs{A}(\bs{y}) \tensMatOp \big(\bs{e}_{ij} 
    + \nabla \bs{w}_{ij}(\bs{y}) \big)\Big)=\bs{0}
        \ \text{on $Y$}.
\end{equation}

Having the functions \(\bs{\phi}_{ij}\) from \eqref{eq:defCellPhi} 
and \eqref{eq:cellprobY} at hand, the coefficients of the 
homogenized elasticity tensor $\bs{A}^\ast$ can then be 
computed in accordance with \eqref{eq:coefficient}. The 
homogenized solution $\bs{u}^\ast$ derived by the homogenized 
tensor \(\bs{A}^{\ast}\) converges for \(\alpha\to 0\) to the 
effective solution at the rate \(\mathscr{O}(\sqrt{\alpha})\) 
with respect to the $H^1$-norm, see \cite{AB} for example.

In the case of a perforated plate, i.e., where we have $\bs{A}_2\to 0$ 
which corresponds to a void given by the domain $D$, the 
cell problems become
\begin{equation}\label{eq:cellprob}
%=======================================================
\begin{aligned}
\div\Big( \bs{A}(\bs{y}) \tensMatOp \big(\bs{e}_{ij} + \nabla \bs{w}_{ij}(\bs{y}) \big)\Big)&=\bs{0}
&&\text{in $Y\setminus\overline{D}$},\\
\big(\bs{A} \tensMatOp \nabla\bs{w}_{ij}\big)\bs{n} &= -\big(\bs{A} \tensMatOp \bs{e}_{ij}\big)\bs{n}
&&\text{on $\partial{D}$}.
\end{aligned}
\end{equation}
The homogenized equation reads
\[
-\div \big( \bs{A}^{\ast}( D ) \tensMatOp \nabla \bs{u}(\bs{x}) \big) 
= (1-|D|)\bs{f}(\bs{x})
\]
with the effective tensor $\bs{A}^{\ast}$ given by
\begin{equation} \label{eq:effTensEntries}
%=======================================================
a_{ijkl}^{\ast}( D ) = \int_{Y\setminus\overline{D}}
f(\bs{y}) \dInt\bs{y}
\quad\text{with}\quad
f(\bs{y}) \coloneqq \big( \bs{A}(\bs{y}) 
\tensMatOp \nabla\bs{\phi}_{il}(\bs{y}) \big) 
: \nabla\bs{\phi}_{jk}(\bs{y}).
\end{equation}

Note that we will solely consider the case of the perforated 
plate in the rest of the article. In particular, we shall study
how random perturbations of the inclusion affect the effective 
tensor.

%==========================================================
\subsection{Representation and perturbation of the void}
%==========================================================
Let \(D\) be a star-shaped domain with center point \(\bs{y}_c\) 
and let \(\hat{\bs{e}}_0 \in {\mathbb{S}}^{d-1}\) denote a point on the 
unit sphere \({\mathbb{S}}^{d-1}\) which serves as radial direction 
in $D$. We thus can parametrize the boundary \(\partial{D}\) 
according to
\begin{equation} \label{eq:funcGamma}
%===================================
\bs{\gamma}(\hat{\bs{e}}_0) \coloneqq \bs{y}_c + r(\hat{\bs{e}}_0)\hat{\bs{e}}_0
\end{equation}
with the radial function \(r \in C^2({\mathbb{S}}^{d-1},\R_{>0})\).

For any point \(\bs{y}\in Y\setminus\{\bs{y}_c\}\), we write 
\(\bs{y} = \bs{y}_c + \rho(\bs{y}) \hat{\bs{\phi}}(\bs{y})\) 
and consider the functions
\begin{equation} \label{eq:funcsRhoHPhiPsi}
%==============================================
\rho(\bs{y})=\|\bs{y} - \bs{y}_c\|_2,
\quad
\hat{\bs{\phi}}(\bs{y})\coloneqq\frac{\bs{y}-\bs{y}_c}{\rho(\bs{y})} 
\in {\mathbb{S}}^{d-1},
\quad
\psi(\bs{y}) \coloneqq r\big(\hat{\bs{\phi}}(\bs{y})\big) - \rho(\bs{y}).
\end{equation}
There holds that
\[
\nabla\rho(\bs{y}) = \frac{\bs{y}-\bs{y}_c}{\rho(\bs{y})} = \hat{\bs\phi}(\bs{y})
\quad\text{and}\quad
\nabla \hat{\bs\phi}(\bs{y}) = \frac{1}{\rho(\bs{y})}
\big(\delta_{ij}-\hat{\phi}_i(\bs{y})\hat{\phi}_j(\bs{y})\big)_{i,j=1}^d.
\]

Given a function \(f \in C^1({\mathbb{S}}^{d-1})\), we define 
its extension in radial direction and its spherical gradient as
\[
\tilde{f}(\bs{y}) \coloneqq f\big(\hat{\bs{\phi}}(\bs{y})\big)
\quad\text{and}\quad
\nabla_{\mathbb{S}} f(\hat{\bs{\phi}}(\bs{y})) 
\coloneqq \rho(\bs{y})\,\nabla\tilde f(\bs{y}).
\]
The function \(\tilde{f}\) then satisfies 
\(\tilde{f}\big(\bs{y}_c+\lambda(\bs{y}-\bs{y}_c)\big)=\tilde{f}(\bs{y})\) 
for all \(\lambda>0\) and differentiating this equality with respect to 
\(\lambda\) and evaluating at \(\lambda=1\) yields
\[
\langle \nabla\tilde{f}(\bs{y}) , \bs{y}-\bs{y}_c \rangle = 0
\quad\Longrightarrow\quad
\langle \nabla_{\mathbb{S}} f\big(\hat{\bs{\phi}}(\bs{y})\big) , 
\hat{\bs{\phi}}(\bs{y}) \rangle = 0
\]
by multiplying and dividing by \(\rho(\bs{y})\). Hence, the level-set 
function \(\psi:Y\rightarrow\R\) as defined in \eqref{eq:funcsRhoHPhiPsi} 
satisfies \(\{\bs{y}\in Y\mid \psi(\bs{y})=0\} = \partial{D}\) while
\[
\nabla\psi(\bs{y}) = \frac{1}{\rho(\bs{y})}\,
\nabla_{\mathbb{S}} r\big(\hat{\bs{\phi}}(\bs{y})\big) - \hat{\bs{\phi}}(\bs{y})
\quad\text{and}\quad
\lVert\nabla\psi(\bs{y})\rVert_2^2 
= 1 + \frac{\big\lVert\nabla_{\mathbb{S}} 
r\big(\hat{\bs{\phi}}(\bs{y})\big)\big\rVert_2^2}{\rho(\bs{y})^2},
\]
compare \cite{SZ92}. Especially, the normal vector to 
the boundary \(\partial{D}\) in the point $\bs{y}\in
\partial{D}$ is given by
\begin{equation} \label{eq:normalVec}
%===================================
\bs{n}(\bs{y}) = \frac{\nabla\psi(\bs{y})}{\big\lVert\nabla\psi(\bs{y})\big\rVert_2^2} 
= \frac{\nabla_{\mathbb{S}} r\big(\hat{\bs{\phi}}(\bs{y})\big) 
- r\big(\hat{\bs{\phi}}(\bs{y})\big)\hat{\bs{\phi}}(\bs{y})}
{\sqrt{r\big(\hat{\bs{\phi}}(\bs{y})\big)^2 
+ \big\lVert\nabla_{\mathbb{S}} r\big(\hat{\bs{\phi}}(\bs{y})\big)\big\rVert_2^2}}.
\end{equation}
Since \(\rho(\bs{y})<r\big(\hat{\bs{\phi}}(\bs{y})\big)\) 
for \(\bs{y}\in D\setminus\{\bs{y}_c\}\), \(\nabla\psi(\bs{y})\) 
points inward into \(D\),which implies that \(\bs{n}\) denotes 
the inward pointing normal. 

Note that \(\psi\) inherits \(C^k\)-regularity in a 
neighborhood of \(\partial{D}\) if the the radial
function in the parametric representation \eqref{eq:funcGamma} 
is $C^k$-smooth. Furthermore, for any function \(\bs{g}(\bs{y})
\coloneqq v(\bs{y})\hat{\bs{\phi}}(\bs{y})\) with a scalar function 
\(v:Y\rightarrow\R\) we obtain
\begin{equation} \label{eq:ngZero}
%=======================================
\langle \bs{n} , \bs{g} \rangle =
\frac{\langle \nabla_{\mathbb{S}} r , \bs{g} \rangle - \langle r\hat{\bs{\phi}} , 
\bs{g} \rangle}{\sqrt{r^2 + \lVert\nabla_{\mathbb{S}} r\rVert_2^2}}
= -\frac{r v}{\sqrt{r^2 + \lVert\nabla_{\mathbb{S}} r\rVert_2^2}}
\quad\text{on \(\partial{D}\)}.
\end{equation}

We perturb the periodically repeating pattern in the microstructure 
of the material by varying the boundary of the inclusion. We consider 
thus (smooth) perturbation fields \(\bs{h}:Y\to Y\), which satisfy
\(
\bs{h}(\bs{y})\coloneqq r_{\bs{h}}\big(\hat{\bs{\phi}}(\bs{y})\big)\hat{\bs{\phi}}(\bs{y})
\)
in a neighbourhood of $\partial{D}$ and vanish at the boundary 
of the microscopic cell $Y$, i.e.~$\bs{h}\big|_{\partial Y} = 0$.
Therefore, a parametrization of the boundary of the perturbed domain 
is given with a small factor \(\varepsilon\in [0,\varepsilon_0]\) by
\begin{equation} \label{eq:defedCircRKappa}
%===========================================
\bs{\gamma}_{\bs{h}}^{\varepsilon}(\hat{\bs{e}}_0) 
= \bs{y}_c + \big( r(\hat{\bs{e}}_0) 
+ \varepsilon r_{\bs{h}}(\hat{\bs{e}}_0) \big) \hat{\bs{e}}_0.
\end{equation}

\begin{remark}\label{rem:twoD}
%=========================================
In the two-dimensional case, as considered in our numerical 
implementation, we set \(\bs{y}_c\coloneqq(0.5,0.5)^\intercal\). The radial
unit vector is \(\hat{\bs{e}}_0(\phi) = (\cos\phi,\sin\phi)^{\intercal}\) 
for \(\phi\in [0,2\pi)\) while \(\hat{\bs{\phi}}(\bs{y}) = 
\hat{\bs{e}}_0\big(\beta(\bs{y})\big)\) with \(\beta(\bs{y})\coloneqq
\operatorname{atan2}(y_{2}-y_{c,2},y_{1}-y_{c,1})+\pi\in[0,2\pi)\), where 
the function \(\operatorname{atan2}(y,x)\) returns the angle between the 
positive \(x\)-axis and the point \((x,y)\). % For \(\phi\in [0,2\pi)\), 
% the basis functions are then \(Y_k\big(\hat{\bs{e}}_0(\phi)\big) = \sin(k\phi)\) 
% for \(k<0\) and \(Y_k\big(\hat{\bs{e}}_0(\phi)\big) = \cos(k\phi)\) for \(k\ge 0\). 
Especially, using the perpendicular unit vector \(\hat{\bs{e}}_0^{\perp}(\phi) 
= (-\sin\phi,\cos\phi)^{\intercal}\), the normal is given by the expression 
\[
\bs{n}(\phi) = \frac{r'(\phi)\hat{\bs{e}}_0^\perp(\phi) 
- r(\phi)\hat{\bs{e}}_0(\phi)}{\sqrt{r(\phi)^2 + r'(\phi)^2}}.
\]
\end{remark}

%======================================================
\subsection{First order shape derivative}
%======================================================
Given a perturbation field \(\bs{h}\in C_0^2(Y,Y)\), we 
define $\theta_{\bs{h}}\coloneqq\langle\bs{h},\bs{n}\rangle$,
where \(\bs{n}\in C^1(\partial{D},\mathbb{R}^d)\) is the 
inward pointing normal vector of the inclusion \(D\) as 
defined in \eqref{eq:normalVec}. According to \cite{FH}, 
we get the following result concerning the local 
shape derivative of the cell problem. Note that 
$\div_{\bs{\tau}}$ and $\nabla_{\bs{\tau}}$ denote 
in the sequel the surface divergence and the surface 
gradient, respectively, given by 
\[
\div_{\bs\tau}\bs{v} = \div \tilde{\bs{v}} 
- (\operatorname{D}\tilde{\bs{v}})\bs{n}\cdot\bs{n} 
\quad\text{and}\quad
\nabla_{\bs{\tau}}\bs{v} 
= \nabla\bs{v}-\langle\nabla\bs{v},\bs{n}\rangle\bs{n}.
\]

\begin{lemma}[Shape derivative of the cell problem]
\label{lem:eqSysShapDerPerfPl}
%================================================================
The shape derivative \(\delta \bs{\phi}_{rs}\) in 
\(\HPnorm{Y\setminus\overline{D}}\) of the cell function 
\(\bs{\phi}_{rs} = \bs{y}_{rs} + \bs{w}_{rs}\) is the unique 
solution in \(Y\setminus\overline{D}\) of the problem
\begin{equation}\label{eq:shapder}
%==============================================
\begin{aligned}
\div\left( \bs{A} \tensMatOp \nabla \delta \bs{\phi}_{rs} \right) 
&= \bs{0} && \text{in } Y \setminus \overline{D}, \\ 
\left( \bs{A} \tensMatOp \nabla \delta \bs{\phi}_{rs} \right) \bs{n} 
&= \div_{\bs{\tau}} \big( \theta_{\bs{h}}
\left( \bs{A} \tensMatOp \nabla \bs{\phi}_{rs} \right) \big) 
&& \text{on } \partial D,
\end{aligned}
\end{equation}
with periodic boundary conditions on \(\partial Y\).
\end{lemma}

In order to compute an approximation of \(\delta\bs{\phi}_{rs}\), 
we multiply \eqref{eq:shapder} by a test function and apply 
integration by parts which amounts to the following variational problem: 
find \(\delta\bs{\phi}_{rs}\in\HPnorm{Y\setminus\overline{D}}\) 
such that
\begin{equation}\label{eq:varFormShDerPerfPl}
%=================================================
\int_{Y\setminus\overline{D}} \big( \bs{A} \tensMatOp 
\nabla \delta \bs{\phi}_{rs} [\bs{h}] \big) : \nabla \bs{v} \dInt\bs{y} 
= \int_{\partial D} \theta_{\bs{h}} \left( \bs{A} \tensMatOp 
\nabla \bs{\phi}_{rs} \right) : \nabla_{\bs{\tau}} \bs{v} \dInt o
\end{equation}
holds for all \(\bs{v}\in\HPnorm{Y\setminus\overline{D}}\).
We will be using this variational formulation in the finite 
element solver.

\begin{theorem}[Shape derivative of the effective tensor] 
\label{thm:shDerHole}
%======================================================
Let \(\bs{n}\in C^1(\partial{D},\mathbb{R}^d)\) be the normal 
vector along \(\partial{D}\) as given by \eqref{eq:normalVec}. 
The first order shape derivative \(\delta\bs{\phi}_{rs}\in
\HPnorm{Y\setminus\overline{D}}\) of the coefficients 
\eqref{eq:effTensEntries} of the effective tensor is given by
\[
\delta a_{ijkl}^{\ast} (D)[\bs{h}] 
= \int_{\partial D} \theta_{\bs{h}} \left(\bs{A} 
\tensMatOp \nabla \bs{\phi}_{il}\right): \nabla \bs{\phi}_{jk} \dInt o.
\]
\end{theorem}

\begin{proof}
The coefficients \eqref{eq:effTensEntries} are given as the 
integral over \(Y\setminus\overline{D}\) and the cell 
functions \(\bs{\phi}_{il}\) and \(\bs{\phi}_{jk}\) are 
given by \eqref{eq:defCellPhi} and \eqref{eq:cellprob},
the latter depending on the interface \(D\). Therefore,
we obtain
\[
\begin{aligned}
\delta a_{ijkl}^{\ast} (D)[\bs{h}] 
&= \int_{Y\setminus\overline{D}}\! \left(\bs{A} \tensMatOp 
\nabla \delta\bs{\phi}_{il}\right): \nabla \bs{\phi}_{jk} \dInt\bs{y} 
+  \int_{Y\setminus\overline{D}}\! \left(\bs{A} \tensMatOp 
\nabla \bs{\phi}_{il}\right): \nabla \delta\bs{\phi}_{jk} \dInt\bs{y} \\
&\qquad\qquad+ \int_{\partial D} \theta_{\bs{h}}
\left(\bs{A} \tensMatOp \nabla \bs{\phi}_{il}\right): \nabla \bs{\phi}_{jk} \dInt o,
\end{aligned}
\]
where we interchanged the order of classical and shape derivative 
as stated with proof in \cite[Lemma 28]{CRMSP18} or as found in the 
standard literature on shape optimization in e.g.\ \cite[Chpt.\ 2]{SZ92} 
or \cite[Chpt.\ 4]{DZ11}. By taking \(\delta\bs{\phi}_{il},
\delta\bs{\phi}_{jk}\in\HPnorm{Y\setminus\overline{D}}\) 
as test functions in the variational formulation 
\begin{equation}\label{eq:cellprobVariational}
%====================================================
\int_{Y\setminus{D}} \big(\bs{A}(\bs{y})\tensMatOp 
(\bs{e}_{rs} + \nabla\bs{w}_{rs}) \big) : \nabla\bs{v} \dInt\bs{y} = 0
\end{equation}
of the cell problem \eqref{eq:cellprob}, we get the expected result.
\end{proof}

%======================================================
\subsection{Second order shape derivative}
%======================================================
To compute the second order shape derivative of the coefficients 
of the homogenized tensor, we will use the following two lemmas.
Note that the mean curvature $\mathcal{H}$ is defined by $\mathcal{H} = 
\div_{\bs{\tau}} \bs{n}$, compare e.g.~\cite[Def.~5.4.7]{HP}.

\begin{lemma}[{\cite[Thm.~5.4.17]{HP}}]
\label{lem:ShDerIntOnBdry}
%=================================================
Let \(D\subset\R^d\) be a bounded Lipschitz domain 
of class \(C^2\) and let \(g:D\mapsto H^2(D)\). 
Then, the boundary cost functional
\[
G(D)=\int_{\partial D} g(D;\bs{x}) \dInt o
\]
is shape-differentiable and for all \(\bs{h}\in C_0^2(\R^d,\R^d)\) 
we have
\[
\delta G(D) [\bs{h}] 
= \int_{\partial{D}} \delta g [\bs{h}] \dInt\bs{x} 
+ \int_{\partial D}\theta_{\bs{h}}
(\partial_{\bs{n}} g+\mathcal{H} g) \dInt o.
\]
\end{lemma}

The formula in the next lemma was presented in \cite{S} and has been 
used in combination with the previous lemma to compute second order shape 
derivatives in a variety of works, see e.g.\ \cite[Sct.\ 5.9.6]{HP} in
case of a Dirichlet problem and \cite[Prop.\ 7.2]{ACV} in case of linear 
elasticity. In contrast, we are here concerned with the cell problem 
emerging from homogenization theory.

\begin{lemma}[Computation formula]
\label{lem:SecShDerSimon}
%============================================================
Let \(D\subset\R^d\) be a domain and \(E\) a twice shape-differentiable 
functional. For every perturbation \(\bs{h}\in C_0^2(\R^d,\R^d)\), the 
second shape derivative of the functional \(E = E(D)\) satisfies
\[
\delta^2 E(D)[\bs{h},\bs{h}]
= \delta\big(\delta E(D)[\bs{h}]\big)(D)[\bs{h}]
- \delta E(D) \big[ (\bs{h} \cdot \nabla)\bs{h} \big],
\]
where the vector field \( (\bs{h} \cdot \nabla)\bs{h} \) has the entries
\[
[(\bs{h} \cdot \nabla)\,\bs{h}]_i = \sum_{j=1}^d h_j \partial_j h_i.
\]
\end{lemma}

We will be setting the shape function \(E(D)\) in 
Lemma \ref{lem:SecShDerSimon} to be \(a_{ijkl}^{\ast}(D)\) 
in our computations of the second order shape derivative of 
the coefficients of the homogenized elasticity tensor below. 
To this end, in addition to the normal part $\bs{h}_{\bs{n}}$
of the perturbation field \(\bs{h}\), we denote its tangential 
part by
\(
\bs{h}_{\bs{\tau}}\coloneqq\bs{h}-\theta_{\bs{h}}\bs{n}.
\)
Furthermore, for functions \(\bs{f}:\R^d\rightarrow\R^d\), 
\(g:\R^d\rightarrow\R\), and \(\bs{g}:\R^d\rightarrow\R^d\)
we shall frequently make use of the notation
\begin{equation}\label{eq:notCDotNabla}
%=========================================================
(\bs{f} \cdot \nabla)\, g = \langle \nabla g , \bs{f} \rangle
\quad\text{and}\quad
(\bs{f} \cdot \nabla)\,\bs{g} = (\nabla \bs{g}) \bs{f}.
\end{equation}

We find the following expression for the second order 
shape derivative of the effective tensor.

\begin{theorem}[Second order shape derivative of the effective tensor]
\label{thm:SecShDer}
%=========================================================
The second order shape derivative of the coefficients 
\eqref{eq:effTensEntries} is
\begin{align*}
&\delta^2 a_{ijkl}^{\ast} (D)[\bs{h},\bs{h}] 
= \int_{\partial D} \theta_{\bs{h}}^2 (\partial_{\bs{n}} + \mathcal{H}) 
\big( ( \bs{A} \tensMatOp \nabla \bs{\phi}_{il} ): \nabla \bs{\phi}_{jk} \big) \dInt o \\
&\qquad - 2\int_{Y\setminus\overline{D}}(\bs{A}\tensMatOp
\nabla\delta\bs{\phi}_{il}[\bs{h}]):\nabla\delta\bs{\phi}_{jk}[\bs{h}]\dInt\bs{y} 
+ \int_{\partial D} Z_{\bs{h}} ( \bs{A} \tensMatOp 
\nabla \bs{\phi}_{il} ): \nabla \bs{\phi}_{jk} \dInt o,
\end{align*}
where
\[
Z_{\bs{h}}\coloneqq \langle(\nabla\bs{n})\bs{h}_{\bs{\tau}},\bs{h}_{\bs{\tau}}\rangle 
- 2\langle\bs{h}_{\bs{\tau}},\nabla_{\bs{\tau}}\theta_{\bs{h}}\rangle.
\]
\end{theorem}

\begin{proof}
With a perturbation field \(\bs{h}\in C_0^2(Y,Y)\), we write the 
coefficients of the effective tensor and its first shape derivative as
\[
a_{ijkl}^{\ast}(D) = \int_{Y\setminus\overline{D}}f\dInt\bs{y}
\quad\text{and}\quad
\delta a_{ijkl}^{\ast}(D)[\bs{h}] 
= \int_{\partial{D}}\theta_{\bs{h}}f\dInt o,
\]
where $f$ is as defined in \eqref{eq:effTensEntries}. We proceed 
to apply Lemma \ref{lem:ShDerIntOnBdry} to the first order shape 
derivative of the shape functional \(a_{ijkl}^{\ast}(D)\) and obtain
\begin{align*}
\delta\big(\delta a_{ijkl}^{\ast}(D)[\bs{h}]\big)[\bs{h}]
&= \int_{\partial{D}}\delta(\theta_{\bs{h}}f)[\bs{h}]\dInt o
+ \int_{\partial{D}}\theta_{\bs{h}}(\partial_{\bs{n} }
+ \mathcal{H})(\theta_{\bs{h}}f)\dInt o \\
&= \int_{\partial{D}}(\delta\theta_{\bs{h}})[\bs{h}] f\dInt o
+ \int_{\partial{D}}\theta_{\bs{h}}\delta f[\bs{h}]\dInt o \\
&\qquad\qquad\qquad
+ \int_{\partial{D}}\theta_{\bs{h}}^{2}\,(\partial_{\bs{n} }
+ \mathcal{H})f\dInt o
+ \int_{\partial{D}}\theta_{\bs{h}}\,\partial_{\bs{n} }(\theta_{\bs{h}})\,f\dInt o.
\end{align*}
In view of
\[
\delta a_{ijkl}^{\ast}(D)[(\bs{h}\cdot\nabla)\,\bs{h}]
= \int_{\partial{D}}\langle(\bs{h}\cdot\nabla)\,\bs{h},\bs{n} \rangle\,f\dInt o,
\]
we derive by Lemma~\ref{lem:SecShDerSimon} the expression
\begin{align*}
\delta^{2}a_{ijkl}^{\ast}(D)[\bs{h},\bs{h}]
&= \int_{\partial{D}}\theta_{\bs{h}}^{2}\,(\partial_{\bs{n} }+\mathcal{H})f\dInt o
+ \int_{\partial{D}}\theta_{\bs{h}}\delta f[\bs{h}]\dInt o \\
&\qquad + \int_{\partial{D}}
\underbrace{\Big[\delta\theta_{\bs{h}}[\bs{h}]+\theta_{\bs{h}}\,\partial_{\bs{n}}(\theta_{\bs{h}}) 
- \langle(\bs{h}\cdot\nabla)\,\bs{h},\bs{n} \rangle\Big]}_{\eqcolon Z_{\bs{h}}} f\dInt o.
\end{align*}
In view of both perturbation fields being equal 
to \(\bs{h}\), \cite[Thm.~2.1]{NP02} and the notation 
in \eqref{eq:notCDotNabla} yields
\[
Z_{\bs{h}}
=\langle(\nabla\bs{n})\bs{h}_{\bs{\tau}},
\bs{h}_{\bs{\tau}}\rangle
-2\langle\bs{h}_{\bs{\tau}},
\nabla_{\bs{\tau}}\theta_{\bs{h}}\rangle .
\]
In order to deal with the second term \(\int_{\partial{D}}
\theta_{\bs{h}}\,\delta f[\bs{h}] \dInt o\) in the expression 
\(\delta^{2}a_{ijkl}^{\ast}(D)[\bs{h},\bs{h}]\) of the 
second order shape derivative, we consider the variational 
formulation \eqref{eq:cellprobVariational} of the cell problem 
\[
F_{\bs{\phi}_{rs},\vTest}(D) 
\coloneqq \int_{Y\setminus\overline{D}} (\bs{A}\tensMatOp
\nabla\bs{\phi}_{rs}):\nabla \vTest\dInt\bs{y} = 0,
\]
where \(\vTest\in\HPnorm{Y\setminus\overline{D}}\).
Then, we compute the shape derivative $\delta F_{\bs{\phi}_{rs},\vTest}
(D)[\bs{h}]$ of the functional \(F_{\bs{\phi}_{rs},\vTest}(D)\) 
by using \cite[Thm.~5.2.2]{HP} and arrive at
\begin{align*}
&\int_{Y\setminus\overline{D}} (\bs{A}\tensMatOp
\nabla\delta\bs{\phi}_{rs}[\bs{h}]):\nabla \vTest \dInt\bs{y} 
= - \int_{\partial{D}} \theta_{\bs{h}} (\bs{A}\tensMatOp
\nabla\bs{\phi}_{rs}):\nabla \vTest \dInt o.
\end{align*}
We set first \((r,s)=(i,l)\) and the test function \(\vTest\) 
equal to \(\delta\bs{\phi}_{jk}[\bs{h}]\in\HPnorm{Y\setminus\overline{D}}\) 
and then \((r,s)=(j,k)\) and  \(\vTest\) equal to \(\delta\bs{\phi}_{il}[\bs{h}]
\in\HPnorm{Y\setminus\overline{D}}\) to obtain the two equations
\begin{align*}
&\int_{Y\setminus\overline{D}}(\bs{A}\tensMatOp
\nabla\delta\bs{\phi}_{il}[\bs{h}]):\nabla\delta\bs{\phi}_{jk}[\bs{h}]\dInt\bs{y}
= -\int_{\partial{D}}\theta_{\bs{h}}\,(\bs{A}\tensMatOp
\nabla\bs{\phi}_{il}):\nabla\delta\bs{\phi}_{jk}[\bs{h}]\dInt o, \\
&\int_{Y\setminus\overline{D}}(\bs{A}\tensMatOp
\nabla\delta\bs{\phi}_{jk}[\bs{h}]):\nabla\delta\bs{\phi}_{il}[\bs{h}]\dInt\bs{y}
= -\int_{\partial{D}}\theta_{\bs{h}}\,(\bs{A}\tensMatOp
\nabla\bs{\phi}_{jk}):\nabla\delta\bs{\phi}_{il}[\bs{h}]\dInt o.
\end{align*}
Adding these two equations to one another  and using the symmetry of \(\bs{A}\) yields
\[
\int_{\partial{D}}\theta_{\bs{h}}\,\delta f [\bs{h}]\dInt o
= -2\int_{Y\setminus\overline{D}}(\bs{A}\tensMatOp
\nabla\delta\bs{\phi}_{il}[\bs{h}]):\nabla\delta\bs{\phi}_{jk}[\bs{h}]\dInt\bs{y}.
\]
Substituting this identity into the expression for 
\(\delta^{2}a_{ijkl}^{\ast}(D)[\bs{h},\bs{h}]\) completes the proof.
\end{proof}

\begin{remark}
For purely normal perturbations \(\bs{h}=v\bs{n}\), \(v\in\R\),
one has \(\bs{h}_{\bs{\tau}}=0\) and \(Z_{\bs{h}}=0\). 
Thus, the second order shape derivative becomes
\[
\begin{aligned}
\delta^2 a_{ijkl}^{*}[\bs{h},\bs{h}]
&= \int_{\partial D} v^2 (\partial_{\bs{n}} 
+ \mathcal{H}) \big( ( \bs{A} \tensMatOp 
\nabla \bs{\phi}_{il} ): \nabla \bs{\phi}_{jk} \big) \dInt o \\
&\qquad\qquad\qquad\qquad - 2\int_{Y\setminus\overline{D}}(\bs{A}\tensMatOp
\nabla\delta\bs{\phi}_{il}[\bs{h}]):\nabla\delta\bs{\phi}_{jk}[\bs{h}]\dInt\bs{y}.
\end{aligned}
\]
\end{remark}

%======================================================
\subsection{Shape Taylor expansion}
%======================================================
As in \cite{DHP,H}, we can use the first and second 
order shape derivative to linearize the effective
tensor around the domain $D\subset Y$ by means
of a second order shape Taylor expansion. To this end, 
consider a perturbation field $\bs{h}\in\big[C_0^{2,1}(Y)\big]^d$. 
We then vary the interface by perturbing the inclusion 
\(D\) by the direction of \(\bs{h}\) multiplied with a 
small factor \(\varepsilon\in [0,\varepsilon_0]\), i.e., we
consider the perturbed domain
\[
D_\varepsilon[\bs{h}]\coloneqq 
\{\bs{x}+\varepsilon\bs{h}(\bs{x}):\bs{x}\in D\}.
\]
In view of the first and second order shape derivative 
of the coefficient \(a_{ijkl}^\ast\) of the effective 
tensor we then arrive at
\begin{equation}\label{eq:shapTaylor}
%=======================================================
a_{ijkl}^{\ast}(D_\varepsilon[\bs{h}]) 
= a_{ijkl}^{\ast}( D ) 
+ \varepsilon \delta a_{ijkl}^{\ast}(D)[\bs{h}]
+ \frac{\varepsilon^2}{2} \delta^2 a_{ijkl}^{\ast}(D)[\bs{h},\bs{h}] 
+ \mathcal{O}(\varepsilon^3).
\end{equation}
We mention that the bound on the linearization error 
is uniform if we restrict ourselves to the class of 
perturbation fields $\bs{h}$ such that $\|\bs{h}\|_{[C^{2,1}(Y)]^d}
\le 1$ provided that $\varepsilon_0$ is sufficiently small.

%======================================================
\section{Perturbation approach for random inclusions}
\label{sec:randomness}
%======================================================
We now assume that the inclusion is random. To this end, 
let $(\Omega,\mathcal{F},\mathbb{P})$ be a complete probability 
space with $\sigma$-field $\mathcal{F}\subset 2^\Omega$ and 
probability measure $\mathbb{P}$. Consider the nominal 
domain $D\Subset Y$ and assume a random field
\[
\bs{h}\in L^2\big(\Omega;\big[C_0^{2,1}(Y)\big]^d\big).
\]
Then, we shall consider the class of random inclusions given by 
\[
D_\varepsilon[\bs{h}(\omega)]\coloneqq 
\{\bs{x}+\varepsilon\bs{h}(\bs{x},\omega):\bs{x}\in D\},\quad \omega\in\Omega.
\]
In view of the shape Taylor expansion \eqref{eq:shapTaylor},
we readily conclude the stochastic counterpart
\begin{equation}\label{eq:randShapTaylor}
%=======================================================
\begin{aligned}
a_{ijkl}^{\ast}(D_\varepsilon[\bs{h}(\omega)]) 
&= a_{ijkl}^{\ast}( D ) 
+ \varepsilon \delta a_{ijkl}^{\ast}(D)[\bs{h}(\omega)]\\
&\qquad\qquad+ \frac{\varepsilon^2}{2} 
\delta^2 a_{ijkl}^{\ast}(D)[\bs{h}(\omega),\bs{h}(\omega)] 
+ \mathcal{O}(\varepsilon^3).
\end{aligned}
\end{equation}
Based on this random shape Taylor expansion, we can prove the 
following result, compare also \cite{DHP,H}.

\begin{theorem}\label{thm:convergence}
%=============================================
Assume that the random field $\bs{h}$ is centered, that is 
$\mathbb{E}\big(\bs{h}(\omega)\big) = \bs{0}$. Then, there holds
\begin{equation}\label{eq:expectation}
%==============================================
\mathbb{E}\big(a_{ijkl}^{\ast}(D_\varepsilon[\bs{h}(\omega)])\big) 
= a_{ijkl}^{\ast}( D )
+ \frac{\varepsilon^2}{2}\mathbb{E}\big(\delta^2 a_{ijkl}^{\ast}(D)
[\bs{h}(\omega),\bs{h}(\omega)] \big)
+ \mathcal{O}(\varepsilon^3)
\end{equation}
while the variance satisfies
\begin{equation}\label{eq:variance}
%==============================================
\mathbb{V}\big(a_{ijkl}^{\ast}(D_\varepsilon[\bs{h}])\big)
= \varepsilon^2\mathbb{V}\big(\delta a_{ijkl}^{\ast}(D)[\bs{h}(\omega)] \big)
+ \mathcal{O}(\varepsilon^3).
\end{equation}
If the third order moment of the random field vanishes, then the truncation
error in \eqref{eq:expectation} and \eqref{eq:variance} is even of fourth 
order $\mathcal{O}(\varepsilon^4)$.
\end{theorem}

\begin{proof}
Taking the expectation on both sides of of the random shape 
Taylor expansion \eqref{eq:randShapTaylor}, we obtain by the 
linearity of the expectation
\begin{align*}
\mathbb{E}\big(a_{ijkl}^{\ast}(D_\varepsilon[\bs{h}(\omega)])\big)
&= a_{ijkl}^{\ast}( D )
+ \varepsilon \mathbb{E} \big( \delta a_{ijkl}^{\ast}(D)[\bs{h}(\omega)]\big) \\
&\qquad\qquad + \frac{\varepsilon^2}{2}\mathbb{E}\big(\delta^2 
a_{ijkl}^{\ast}(D)[\bs{h}(\omega),\bs{h}(\omega)] \big) 
+ \mathcal{O}(\varepsilon^3),
\end{align*}
The shape derivative $\delta a_{ijkl}^{\ast}(D)[\bs{h}(\omega)]$
is given in accordance with Theorem \ref{thm:shDerHole}. Thus, 
applying Fubini's theorem and exploiting that the random field 
$\bs{h}$ is centered, we arrive at
\begin{equation} \label{eq:expLinTermZero}
%=============================================
\mathbb{E}\big(\delta a_{ijkl}^{\ast}(D)[\bs{h}(\omega)]\big) 
= \int_{\partial{D}}\langle\mathbb{E}\big(\bs{h}(\omega)\big),\bs{n}\rangle
    \big((\bs{A}\tensMatOp\nabla\bs{\phi}_{il}):\nabla\bs{\phi}_{jk}\big)\dInt o = 0.
\end{equation}
This proves the formula for the expectation. 

For the formula of the variance, we use the
random shape tensor expansion \eqref{eq:randShapTaylor}
to obtain
\[
a_{ijkl}^{\ast}(D_\varepsilon[\bs{h}(\omega)]) - a_{ijkl}^{\ast}( D )
= \varepsilon\delta a_{ijkl}^{\ast}(D)[\bs{h}(\omega)]
+ \frac{\varepsilon^2}{2}\delta^2 a_{ijkl}^{\ast}(D)[\bs{h}(\omega),\bs{h}(\omega)]
+ \mathcal{O}(\varepsilon^3)
\]
and conclude
\begin{align*}
\mathbb{V}\big(a_{ijkl}^{\ast}(D_\varepsilon[\bs{h}])\big)
&= \mathbb{E}\Big(\big(a_{ijkl}^{\ast}(D_\varepsilon[\bs{h}(\omega)]) - a_{ijkl}^{\ast}( D )\big)^2\Big)\\
&= \varepsilon^2 \mathbb{E}\Big(\big(\delta a_{ijkl}^{\ast}(D)[\bs{h}(\omega)]\big)^2\Big) \\
&\qquad+ \varepsilon^3 \mathbb{E}\big(\delta a_{ijkl}^{\ast}(D)[\bs{h}(\omega)]
    \delta^2 a_{ijkl}^{\ast}(D)[\bs{h}(\omega),\bs{h}(\omega)]\big)
+ \mathcal{O}(\varepsilon^4).
\end{align*}

The third order term in $\varepsilon$ of the expansions 
of the expectation and the variance vanish whenever the 
third order moment of $\bs{h}$ vanishes. This 
completes the proof.
\end{proof}

We shall explain how to compute the ingredients for the 
above expansions. To this end, we note that $\bs{h}(\omega)$ 
is a random vector field, which we assume to be given by the expansion
\begin{equation}\label{eq:KL}
%======================================
\bs{h}(\bs{x},\omega) = \sum_{m=1}^M \bs{h}_m(\bs{x}) Y_m(\omega),
\end{equation}
where $\{\bs{h}_m\}_{m=1}^M$ are vector-valued functions contained
in $\big[C^{2,1}(Y)\big]^d$ and $\{Y_m\}_{m=1}^M$ are mutually
independent and uniformly distributed random variables of variance 1, 
i.e., $Y_m\sim\mathcal{U}([-\sqrt{3},\sqrt{3}])$.
Thus, by using Fubini's theorem
\begin{align*}
&\mathbb{E}\Big(\big(\delta a_{ijkl}^{\ast}(D)[\bs{h}(\omega)]\big)^2\Big)\\
&\qquad= \int_{\partial{D}} \int_{\partial{D}} 
\int_\Omega\langle\bs{h}(\bs{x}),\bs{n}(\bs{x})\rangle
\langle\bs{h}(\bs{y}), \bs{n}(\bs{y})\rangle 
\dInt\mathbb{P}(\omega) f(\bs{x}) f(\bs{y})
\dInt o_{\bs{x}} \dInt o_{\bs{y}},
\end{align*}
where $f$ is as defined in \eqref{eq:effTensEntries}, we obtain
\[
\mathbb{E}\Big(\big(\delta a_{ijkl}^{\ast}(D)[\bs{h}(\omega)]\big)^2\Big)
= \sum_{m=1}^M \bigg(\int_{\partial{D}} 
\langle \bs{h}_m, \bs{n}\rangle 
\big((\bs{A}\tensMatOp\nabla\bs{\phi}_{il}):\nabla\bs{\phi}_{jk}\big) 
\dInt o_{\bs{y}} \bigg)^2.
\]

To compute the expansions of the expectation we need 
the expression
\[
\mathbb{E}\big(\delta^2 a_{ijkl}^{\ast} (D)[\bs{h}(\omega),\bs{h}(\omega)]\big) = A + B + C,
\]
which we split into three terms in accordance with Theorem~\ref{thm:SecShDer}.
The first one is in complete analogy to above given by
\begin{align*}
A &= \mathbb{E}\bigg(\int_{\partial D} \langle\bs{h}(\omega),\bs{n}\rangle^2 
(\partial_{\bs{n}} + \mathcal{H}) \big( ( \bs{A} \tensMatOp 
\nabla \bs{\phi}_{il} ): \nabla \bs{\phi}_{jk} \big) \dInt o\bigg)\\
&= \int_{\partial D} (\partial_{\bs{n}} + \mathcal{H})
\big( ( \bs{A} \tensMatOp \nabla \bs{\phi}_{il} ): \nabla \bs{\phi}_{jk} \big)
\sum_{m=1}^M\langle\bs{h}_m,\bs{n}\rangle^2 \dInt o.
\end{align*}
Again by means of Fubini's theorem, the second term is 
\begin{align*}
B &= \mathbb{E}\bigg(\int_{Y\setminus\overline{D}}
\big(\bs{A}\tensMatOp\nabla\delta\bs{\phi}_{il}[\bs{h}(\omega)]\big)
:\nabla\delta\bs{\phi}_{jk}[\bs{h}(\omega)]\dInt\bs{y}\bigg)\\
&= \sum_{m=1}^M \int_{Y\setminus\overline{D}}
\big(\bs{A}\tensMatOp\nabla\delta\bs{\phi}_{il}[\bs{h}_m]\big)
:\nabla\delta\bs{\phi}_{jk}[\bs{h}_m]\dInt\bs{y}\bigg),
\end{align*}
since the boundary value problems \eqref{eq:shapder} for 
the local shape derivatives are linear. The third term is 
computed likewise in accordance with
\begin{align*}
C &= \mathbb{E}\bigg(\int_{\partial D} Z_{\bs{h}(\omega)} \big( ( \bs{A} \tensMatOp 
    \nabla \bs{\phi}_{il} ): \nabla \bs{\phi}_{jk} \big) \dInt o\bigg)\\
&= -\int_{\partial D} \big((\bs{A} \tensMatOp 
    \nabla \bs{\phi}_{il} ): \nabla \bs{\phi}_{jk} \big)
  \bigg(2\sum_{m=1}^M \langle(\bs{h}_{m,\bs{\tau}}\cdot\nabla)\,\bs{h}_m,\bs{n} \rangle
  +\langle\bs{h}_{m,\bs{\tau}},(\nabla \bs{n} )\bs{h}_{m,\bs{\tau}}\rangle\bigg)
 \dInt o.
\end{align*}

%======================================================
\section{Implementation and validation}
\label{sec:implementation}
%======================================================
We shall discuss the implementation of the proposed approach
in two spatial dimensions. Generalizing this to three spatial 
dimensions is straightforward, but of course much more complex 
to implement and significantly more computationally expensive.

%======================================================
\subsection{Discretization of the void}
%======================================================
We first discuss how to represent the random void 
$D(\omega)$. Since its boundary $\partial D(\omega)$ 
suffices to describe the topological situation, we just 
need to prescribe a parametrization of the void. If 
we assume that the given random void is star-shaped, 
we can represent it by means of a random Fourier series
in accordance with \eqref{eq:funcGamma}:
\[
\partial D_\varepsilon(\omega) 
= \big\{\bs{y}_c + r_\varepsilon(\hat{\bs{e}}_0,\omega)\hat{\bs{e}}_0:
    \hat{\bs{e}}_0\in\mathbb{S}^1\big\}
\]
with
\begin{equation} \label{eq:pertVec}
%=======================================
  r_\varepsilon(\hat{\bs{e}}_0,\omega) = r(\hat{\bs{e}}_0)
  + \varepsilon \bigg[ \beta_0 Y_0 + \sum_{m=1}^M\big(\beta_m\cos(m\phi) Y_{m}(\omega)
  + \beta_{-m}\sin(m\phi) Y_{-m}(\omega)\big)\bigg],
\end{equation}
where the coefficients satisfy $(\beta_{-M},\ldots,
\beta_0,\ldots,\beta_M)\in\mathbb{R}^{2M+1}$ and the angle 
$\phi\in[0,2\pi)$ is such that $(\cos\phi,\sin\phi)^\intercal 
= \hat{\bs{e}}_0$. We thus have $\bs{h}_0 = \beta_0\hat{\bs{e}}_0$ 
and
\begin{equation}\label{eq:FourierCoeffs}
%=======================================
\bs{h}_{-m} = \beta_{-m}\sin(m\phi)\hat{\bs{e}}_0,
\quad\bs{h}_{m} = \beta_m\cos(m\phi)\hat{\bs{e}}_0,
\quad m=1,\ldots,M,
\end{equation}
for the restriction of the variation field onto 
the boundary $\partial D(\omega)$. As well known from
the shape optimization literature, the knowledge of 
the boundary variations is completely sufficient to 
compute the shape derivatives entering the asymptotic
expansions of the expectation and variance, see 
e.g.~\cite{DZ11,HP,SZ92}.

%======================================================
\subsection{Finite element discretization}
\label{sec:convFEM}
%======================================================
Consider a family of quasi-uniform triangulations \(\{\mathcal{T}_h\}_h\)
of mesh size $h$ and associated finite element spaces $\{V_h^p\}_h\subset
\big[ H_{\per}^1(Y\setminus\overline{D})\big]^d$ of globally continuous, 
piecewise polynomial ansatz functions of degree $p$. In accordance with 
\cite{B,BS}, interpolation of a given function \(v\in C(Y\setminus
\overline{D})\) by \(v^{h,p}\in V_h^p\) yields the error estimates
\begin{equation} \label{eq:convIneq}
%=====================================
\big\lVert v - v^{h,p}\big\rVert_{0,h} 
\lesssim h^{p+1} | v |_{H^{p+1}(Y\setminus\overline{D})}
\quad\text{and}\quad
\big\lVert v - v^{h,p} \big\rVert_{1,h} 
\lesssim h^{p} | v |_{H^{p+1}(Y\setminus\overline{D})},
\end{equation}
where \(|\cdot|_{H^{p+1}(Y\setminus\overline{D})}\) denotes the 
seminorm in $H^{p+1}(Y\setminus\overline{D})$ and 
\[
\lVert v \rVert_{m,h} \coloneqq 
\sqrt{ \sum_{T\in\mathcal{T}_h} \lVert v \rVert_{H^m(T)}^2}
\] 
is the norm dependent on the triangulation \(\mathcal{T}_h\), 
for which global smoothness of \(u\) is not required.

\begin{figure}
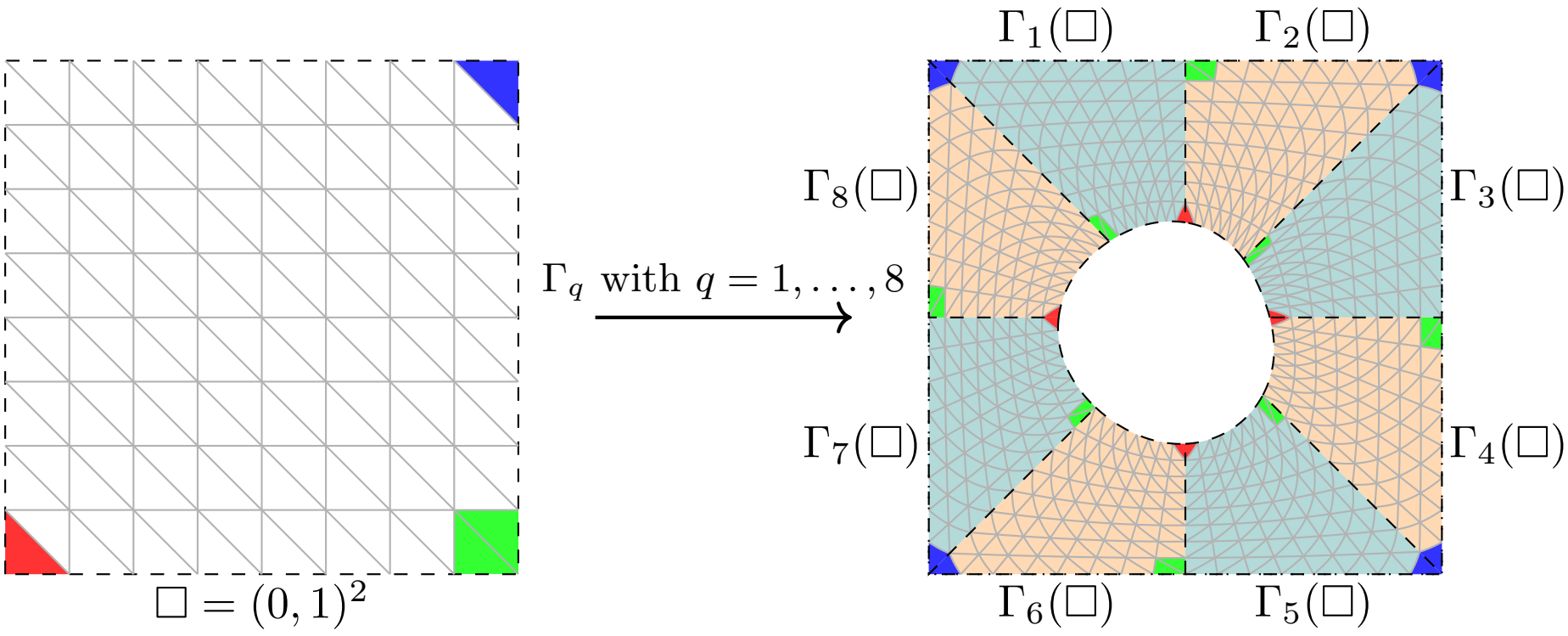

\centering
\begin{tikzpicture}[scale=0.8]
\def\gridspacing{0.125}
\tikzset{mydash/.style={dash pattern=on 1pt off 1pt}}

\begin{scope}[scale=5]
\begin{scope}[shift={(1,0)}]

% Fill the area with the desired color
\input{traPts/boundaryFills.tex}

\foreach \j in {1,...,8} {
\input{traPts/trafoPts\j_sup.txt}
}

\foreach \i in {1,...,29} {
\foreach \j in {1,...,8} {
\input{traPts/trafoPts\j_\i.txt}
}
}

\draw[dotted] (0,0) -- ++(0,1) -- ++(1,0) -- ++(0,-1) -- cycle;

\node[anchor=center] at (0.25,1.06) {\(\Trafo_1(\square)\)};
\node[anchor=center] at (0.75,1.06) {\(\Trafo_2(\square)\)};
\node[anchor=center] at (1.13,0.75) {\(\Trafo_3(\square)\)};
\node[anchor=center] at (1.13,0.25) {\(\Trafo_4(\square)\)};
\node[anchor=center] at (0.75,-0.06) {\(\Trafo_5(\square)\)};
\node[anchor=center] at (0.25,-0.06) {\(\Trafo_6(\square)\)};
\node[anchor=center] at (-0.13,0.25) {\(\Trafo_7(\square)\)};
\node[anchor=center] at (-0.13,0.75) {\(\Trafo_8(\square)\)};

\input{traPts/boundaryOutlines.tex}
\end{scope}

\begin{scope}[shift={(-0.8,0)}]
\fill[red!80] (0,0) -- ++(0,\gridspacing) -- ++(\gridspacing,-\gridspacing) -- cycle;
\fill[blue!80] (1,1) -- ++(-\gridspacing,0) -- ++(\gridspacing,-\gridspacing) -- cycle;
\fill[green!80] (1,0) -- ++(-\gridspacing,0) -- ++(0,\gridspacing) -- ++(\gridspacing,0) -- ++(0,-\gridspacing) -- cycle;

\draw[dashed] (0,0) -- ++(0,1) -- ++(1,0) -- ++(0,-1) -- cycle;
\pgfmathparse{1/\gridspacing}
\let\nbGridLin\pgfmathresult
\pgfmathparse{1/\gridspacing-1}
\let\nbGridLinOne\pgfmathresult

% Draw horizontal lines
\foreach \y in {1,...,\nbGridLinOne} {
\draw[gray!60, thin] (0,\y*\gridspacing) -- ++(1,0);
}
% Draw vertical lines
\foreach \x in {1,...,\nbGridLinOne} {
\draw[gray!60, thin] (\x*\gridspacing,0) -- ++(0,1);
}
% Draw diagonal lines (from top-left to bottom-right)
\foreach \d in {1,...,\nbGridLin} {
\draw[gray!60, thin] (\d*\gridspacing,0) -- (0,\d*\gridspacing);
}
\foreach \d in {1,...,\nbGridLin} {
\draw[gray!60, thin] (\d*\gridspacing,1) -- (1,\d*\gridspacing);
}
\node[anchor=center] at (0.5,-0.06) {\(\square = (0,1)^2\)};
\end{scope}

\begin{scope}[shift={(0.25,0.5)}]
\draw[->, thick] (0.1,0) -- ++(0.5,0) node[midway, above] {\small\(\Trafo_q\) with \(q=1,\ldots,8\)};
\end{scope}

\end{scope}

\end{tikzpicture}
\caption{\label{fig:mesh}%
Visualization of the triangular mesh on level 2 by 
using a parametric coarse grid quadrangulation 
consisting of 8 curved squares.}
\end{figure}

In our implementation, we use parametric finite elements:
Based on a coarse grid parametrization by curved quadrangles, 
we generate a nested sequence of curved triangular meshes 
by dyadic subdivision of each triangle into four. A 
visualization of a mesh on level 4 is found in 
Figure~\ref{fig:mesh}. Once the cell functions 
given by \eqref{eq:defCellPhi} and \eqref{eq:cellprob} 
have been computed, we can calculate the efficient material 
tensor $a_{ijkl}^\ast(D)$ in accordance with 
\eqref{eq:effTensEntries}.

\begin{lemma}
Let 
\[
a_{ijkl}^{\ast,h,p}(D)\coloneqq \int_{Y\setminus\overline{D}} 
\big( \bs{A}\tensMatOp\nabla\bs{\phi}_{il}^{h,p}\big) 
: \nabla\bs{\phi}_{jk}^{h,p}\dInt\bs{y}
\]
denote the finite element approximation to the efficient 
material tensor $a_{ijkl}^\ast(D)$ given by \eqref{eq:effTensEntries}.
Then, there holds the error estimate
\begin{equation}\label{eq:convFEM}
%==================================================
\big|a_{ijkl}^\ast(D)-a_{ijkl}^{\ast,h,p}(D)\big|
\lesssim h^p \Big( \lVert\bs{\phi}_{il} \rVert_{H^{p+1}(Y\setminus\overline{D})}^2 
+ \lVert\bs{\phi}_{jk} \rVert_{H^{p+1}(Y\setminus\overline{D})}^2\Big),
\end{equation}
provided that the boundary $\partial D$ is sufficiently smooth.
\end{lemma}

\begin{proof}
There holds
\begin{align*}
\big| a_{ijkl}^\ast (D) - a_{ijkl}^{\ast,h,p} (D) \big| 
&\leq \bigg| \int_{Y\setminus\overline{D}} 
\left( \bs{A}\tensMatOp\nabla \bs{\phi}_{il}\right) 
: \nabla\big(\bs{\phi}_{jk} - \bs{\phi}_{jk}^{h,p}\big) \dInt\bs{y} \bigg|\\
&\qquad +\bigg| \int_{Y\setminus\overline{D}} \left( \bs{A}\tensMatOp
\nabla \big( \bs{\phi}_{il} - \bs{\phi}_{il}^{h,p}\big) \right) 
: \nabla\bs{\phi}_{jk}^{h,p} \dInt\bs{y} \bigg|.
\end{align*}
The tensor \(\bs{A}\) is bounded and thus, applying the H\"older 
inequality, we obtain
\begin{align*}
\big|a_{ijkl}^\ast (D) - a_{ijkl}^{\ast,h,p} (D)\big| 
&\lesssim\lVert \nabla \bs{\phi}_{il} \rVert_{L^2(Y\setminus\overline{D})}
\big\lVert \nabla \big( \bs{\phi}_{jk} - \bs{\phi}_{jk}^{h,p} \big) 
\big\rVert_{L^2(Y\setminus\overline{D})}\\
&\qquad + \big\lVert \nabla \big( \bs{\phi}_{il} - \bs{\phi}_{il}^{h,p} \big) 
\big\rVert_{L^2(Y\setminus\overline{D})} 
\lVert \nabla \bs{\phi}_{jk}^{h,p}\rVert_{L^2(Y\setminus\overline{D})}.
\end{align*}
Then, in view of the fact that for a function \(v\in H^1(Y\setminus\overline{D})\) 
the relation \(\lVert v \rVert_{H^1(Y\setminus\overline{D})} 
= \lVert v \rVert_{1,h}\) holds and by using the inequality 
\eqref{eq:convIneq}, we obtain
\begin{align*}
&\big| a_{ijkl}^\ast (D) - a_{ijkl}^{\ast,h,p} (D) \big|\\
&\qquad\lesssim 
|\bs{\phi}_{il}|_{H^1(Y\setminus\overline{D})} 
\big\|\bs{\phi}_{jk} - \bs{\phi}_{jk}^{h,p}\big\|_{1,h} 
+ \big\|\bs{\phi}_{il} - \bs{\phi}_{il}^{h,p}\big\|_{1,h}
\big|\bs{\phi}_{jk}^{h,p}\big|_{H^1(Y\setminus\overline{D})}\\
&\qquad\lesssim h^p \Big(\lVert\bs{\phi}_{il} \rVert_{H^{p+1}(Y\setminus\overline{D})}^2 
+ \lVert\bs{\phi}_{jk} \rVert_{H^{p+1}(Y\setminus\overline{D})}^2 \Big),
\end{align*}
where we used Young's inequality in the last step and
\[
\big|\bs{\phi}_{jk}^{h,p}\big|_{H^1(Y\setminus\overline{D})}
\le \big\|\bs{\phi}_{jk}-\bs{\phi}_{jk}^{h,p}\big\|_{1,h}
+ |\bs{\phi}_{jk}|_{H^1(Y\setminus\overline{D})}.
\]
\end{proof}

The convergence rate of computing the coefficients by
the finite element method with piecewise polynomials of 
degree \(p\) is especially important when trying to find 
the number of samples that need to be computed in each 
level of the multilevel sampling approach used later on.

%======================================================
\subsection{Computation of the second order shape derivative}
%======================================================
For computing the second order shape derivative of the
effective material tensor, we need to compute the quantity
\begin{equation}\label{eq:2ndOrderTerm}
%============================================
A = \partial_{\bs{n}}\big( ( \bs{A} 
\tensMatOp \nabla \bs{\phi}_{il} ): \nabla \bs{\phi}_{jk}\big)
\quad\text{on $\partial D$}.
\end{equation}
This requires the knowledge of the derivative of the gradient
of the cell functions which is not defined for finite element 
functions which are only globally continuous. 

Nonetheless, given a finite element function $u_h\in V_h^p$, we can 
solve the equation $\bs{g} = \nabla u_h$ on $Y\setminus\overline{D}$ 
in a variational sense in $V_h^p$: Seek $\bs{g}_h\in [V_h^p]^d$ such that
\[
\int_{Y\setminus\overline{D}} \langle\bs{g}_h,\vTest_h\rangle\dInt \bs{y} 
= \int_{Y\setminus\overline{D}} \langle\nabla u_h,\vTest_h\rangle\dInt\bs{y}
% = -\int_{Y\setminus\overline{D}} u_h \div(\vTest_h) \dInt \bs{y} 
% + \int_{\partial D} u_h \langle\vTest_h,\bs{n}\rangle\dInt o
\]
for all $\vTest_h\in [V_h^p]^d$. In other words, we compute 
the $L^2$-orthogonal projection $\bs{g}_h$ of $\nabla u_h$ 
onto $[V_h^p]^d$. 

In view of Strang's first lemma, the error estimate we obtain is
\[
\|\bs{g}_h-\nabla u\|_{L^2(Y\setminus\overline{D})}
\lesssim h^{p} \|u\|_{H^{p+1}(Y\setminus\overline{D})}.
\]
Inserting the $H^1$-orthogonal projection $P_h(\nabla u)$
of $\nabla u$ onto $\big[V_h^p\big]^d$, we arrive finally 
by the inverse inequality at the estimate
\begin{align*}
\|\nabla(\bs{g}_h - \nabla u)\|_{L^2(Y\setminus\overline{D})}
&\lesssim\|\bs{g}_h - P_h(\nabla u)\|_{H^1(Y\setminus\overline{D})}
 +\|\nabla u - P_h(\nabla u)\|_{H^1(Y\setminus\overline{D})]^d}\\
&\lesssim h^{-1}\|\bs{g}_h - P_h(\nabla u)\|_{L^2(Y\setminus\overline{D})}
+ h^{p-1}\|u\|_{H^{p+1}(Y\setminus\overline{D})}\\
&\lesssim h^{p-1}\|u\|_{H^{p+1}(Y\setminus\overline{D})}.
\end{align*}
We thus obtain systematic convergence for the approximation
of the term \eqref{eq:2ndOrderTerm} when we apply at least 
piecewise quadratic finite element ansatz functions for the 
discretization of the cell problems \eqref{eq:cellprob}.

%======================================================
\subsection{Convergence of the finite element method}
%======================================================
Given $\bs{f}\in [H_{\per}^1(Y)]^n$, we focus first 
on the cell problem
\[
\begin{aligned}
-\div\big( \bs{A}_1\tensMatOp \nabla \bs{u} \big)&=
-\div\big( \bs{A}_1\tensMatOp \nabla \bs{f} \big)
&&\text{in $Y\setminus\overline{D}$},\\
-\div\big( \bs{A}_2\tensMatOp \nabla \bs{u} \big)&=
-\div\big( \bs{A}_2\tensMatOp \nabla \bs{f} \big)
&&\text{in $D$},
\end{aligned}
\]
to test our implementation, where the inclusion \(D\) is 
the one depicted in Figure~\ref{fig:interface}. The composite 
material we consider consists of concrete in \(Y\setminus
\overline{D}\) with the elastic modulus \(E=30\,
\si{\giga\pascal}\) and the Poisson ratio \(\nu=0.2\) 
and of steel in \(D\) with \(E=200\,\si{\giga\pascal}\) and 
\(\nu=0.3\), which corresponds to reinforced concrete 
\cite[Sct.\ 16.2 \& App.\ B.2--3]{CR18}. The particular 
function $\bs{f}$ with which we tested our implementation 
is given by
\begin{equation}\label{eq:anaFuncTest}
%=================================================================
\begin{aligned}
\bs{f}(\bs{y}) =
\begin{pmatrix}
\sin(2 \pi m y_1) \sin(2 \pi n y_2) \\
\cos(2 \pi m y_1) \cos(2 \pi n y_2)
\end{pmatrix}
\quad\text{with}\quad
\bs{y}\in Y,
\end{aligned}
\end{equation}
where \(m=2\) and \(n=3\). The solution $\bs{u}\in [H_{\per}^1(Y)]^n$ 
of this cell problem obviously satisfies $\bs{u}=\bs{f}$.

\begin{figure}[ht]
\centering
\begin{tikzpicture}
\node[anchor=south west,inner sep=0] (image) at (0,0) {
\begin{tabular}{@{}p{\textwidth}@{}}
\includegraphics[width=0.48\textwidth]{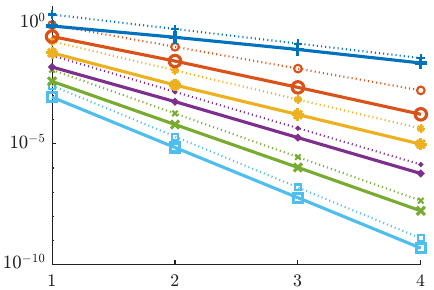}
\includegraphics[width=0.48\textwidth]{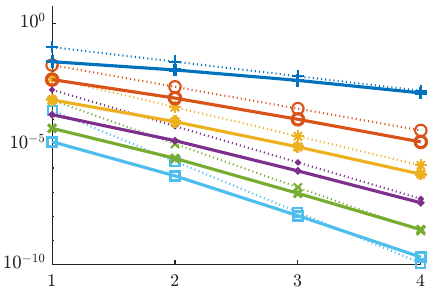}
\end{tabular}};
\path (image.north west) -- (image.north east)
    coordinate[pos=28/100] (c0) 
    coordinate[pos=75/100] (c1);
\path (image.north west) -- (image.south west)
    coordinate[pos=2/100] (r0);
\path (c0 |- r0) node[font=\small,align=center] {Error to the analytical solution};
\path (c1 |- r0) node[font=\small,align=center] {Error to the HighRes solution};
\end{tikzpicture}
\vspace{-7mm}
\caption{\label{fig:conv}%
In both plots: Discretization level \(\ell\) on the 
horizontal axis, polynomial degree on the vertical axis:
\(p=1\) (\legendentry{blueRGB}{solid}{\bPlus}{1}), 
\(p=2\) (\legendentry{redRGB}{solid}{\bCirc}{1}), 
\(p=3\) (\legendentry{orangeRGB}{solid}{\bAsterisk}{1}), 
\(p=4\) (\legendentry{violetRGB}{solid}{\bDotDot}{1}), 
\(p=5\) (\legendentry{greenRGB}{solid}{\bCross}{1}), and 
\(p=6\) (\legendentry{cyanRGB}{solid}{\bSquare}{1}).
The dotted lines are the reference lines \(2^{-\ell(p+1)}\).
Left plot: Error in the approximation of the solution 
of the cell problem adapted to solve the function expressed 
in the closed formula \eqref{eq:anaFuncTest}.
Right plot: Difference of the FEM solution of the cell 
problem on the domain \(Y\setminus D\) presented in 
Figure~\ref{fig:interface} for discretization level \(\ell=4\) 
and polynomial order \(p=9\) and the prolongated solutions 
with lower resolution.}
\end{figure}

We computed the finite element solution $\bs{u}^{h,p}$ up to 
the maximum discretization level $\ell=4$ (which results in $6144$ 
triangles) and up to polynomial degree $p=6$ (which amounts to 
$28$ nodal basis functions per triangle), thus up to $d\times
110977$ (there holds $d=2$ in our implementation) degrees of 
freedom. In the left plot of Figure~\ref{fig:conv}, we see the 
error curves $\|\bs{u}-\bs{u}^{h,p}\|_{L^2(Y)}$ produced by 
our finite element method. The optimal rate of convergence
with respect to the $L^2$-norm is $2^{-\ell(p+1)}$ since 
the interface $\partial D$ is smooth and we use interface 
resolving finite elements, see \cite{LMWZ} for the details.

In our next test example, we regard a porous
medium, i.e., we seek the solution $\bs{u}\in
[H_{\per}^1(Y\setminus\overline{D})]^n$ of the 
cell problem
\[
\begin{aligned}
-\div\big( \bs{A}\tensMatOp \nabla \bs{u} \big)&=
-\div\big( \bs{A}\tensMatOp \nabla \bs{f} \big)
&&\text{in $Y\setminus\overline{D}$},\\
\big(\bs{A} \tensMatOp \nabla\bs{u}\big)\bs{n} 
&= \big(\bs{A}\tensMatOp\nabla\bs{f}\big)\bs{n}
&&\text{on $\partial{D}$}.
\end{aligned}
\]
The porous material we consider is made of polyether 
ether ketone abbreviated as PEEK. This material is 
used in the manufacturing of synthetic bones, as 
seen for example in this review article \cite{Y13} and 
its properties are similar to those of bones with an 
elastic modulus of \(E=3.3\,\si{\giga\pascal}\) and 
Poisson ratio \(\nu=0.38\) (see \cite{A-a+al20}). We 
use the same function $\bs{f}$ from \eqref{eq:anaFuncTest}
as before. But since the exact solution $\bs{u}$ is
not known analytically, we compare the numerical 
approximations with a high resolution solution (HighRes)
at discretization level \(\ell=4\) and polynomial degree
\(p=9\). This corresponds to $4096$ triangles 
and to $45$ nodal ansatz functions per triangle, 
resulting in $2\times167040$ degrees of freedom.
The respective error curves are shown in the right 
plot of Figure~\ref{fig:conv}. We again observe the
optimal rate of convergence $\mathcal{O}(2^{-\ell(p+1)})$
for the $L^2$-error in the asymptotic regime as expected 
from regularity theory.

%======================================================
\subsection{Validation of the perturbation approach}
\begin{figure}[ht]
\centering
\begin{tikzpicture}
\node[anchor=south west,inner sep=0] (image) at (0,0) {
\begin{tabular}{@{}c@{}}
\includegraphics[width=\textwidth,trim = 3mm 4.4cm 0mm 0mm, clip]{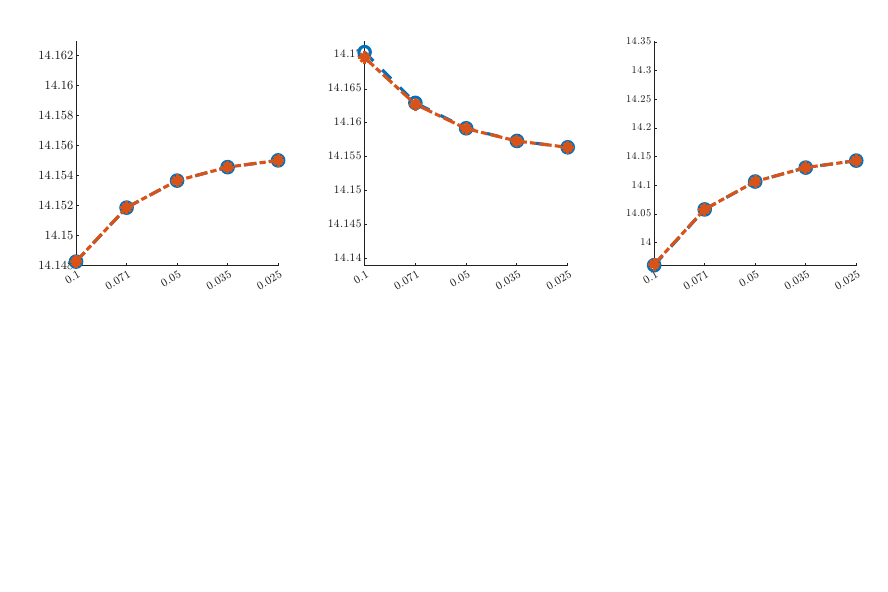} \\[-8mm]
\includegraphics[width=\textwidth,trim = 3mm 5mm 0mm 5.4cm, clip]{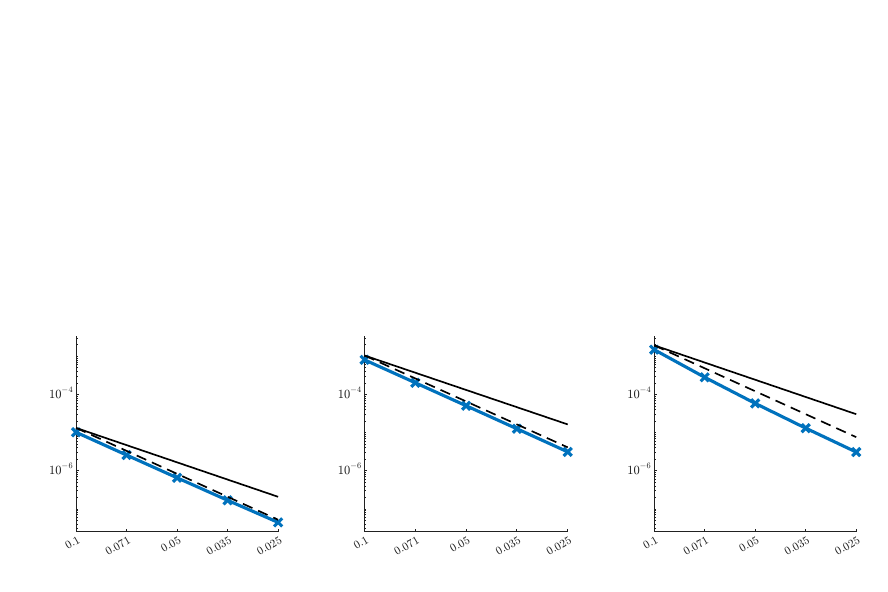}
\end{tabular}};
\path (image.north west) -- (image.north east) 
    coordinate[pos=5/100] (c-1) 
    coordinate[pos=20/100] (c0) 
    coordinate[pos=55/100] (c1)
    coordinate[pos=87/100] (c2);
\path (image.north west) -- (image.south west)
    coordinate[pos=0/100] (r-1) 
    coordinate[pos=8/100] (r0) 
    coordinate[pos=60/100] (r1);
\path (c0 |- r0) node[font=\small,align=center] {Perturbation in\\ 
\(\beta_{-3}\)};
\path (c1 |- r0) node[font=\small,align=center] {Perturbation in\\ 
\(\beta_{-3}\), \(\beta_{0}\) and \(\beta_{5}\)};
\path (c2 |- r0) node[font=\small,align=center] {Perturbation in\\ 
all \(\beta_{-5}\) to \(\beta_{5}\)}; %\\Expected Value
\path (c0 |- r1) node[font=\small] {Error};
\path (c1 |- r1) node[font=\small] {Error};
\path (c2 |- r1) node[font=\small] {Error};
\end{tikzpicture}
\vspace{-7mm}
\caption{\label{fig:resultsPertEV}%
Expected values under coefficient perturbations.
The first row displays the expectation computed via a Gaussian 
quadrature rule (\legendentry{redRGB}{dashdotted}{\bAsterisk}{1}) and those obtained 
by using the perturbation approach in accordance with \eqref{eq:expectation} 
(\legendentry{blueRGB}{dashed}{\bCirc}{1}). The second row shows their absolute 
differences (\legendentry{blueRGB}{solid}{\bCross}{1}) along with a reference line of 
order \(\mathcal{O}(\varepsilon^3)\) (\legendentry{blackRGB}{solid}{}{1}) 
and \(\mathcal{O}(\varepsilon^4)\) (\legendentry{blackRGB}{dashed}{}{1}).}
\end{figure}

\begin{figure}[ht]
\centering
\begin{tikzpicture}
\node[anchor=south west,inner sep=0] (image) at (0,0) {
\begin{tabular}{@{}c@{}}
\includegraphics[width=\textwidth,trim = 3mm 4.4cm 0mm 0mm, clip]{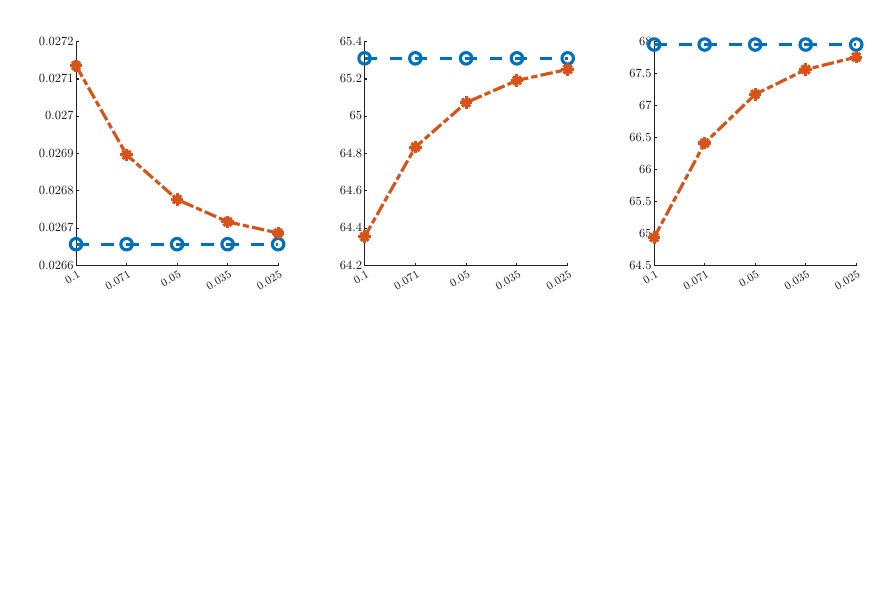} \\[-8mm]
\includegraphics[width=\textwidth,trim = 3mm 5mm 0mm 5.4cm, clip]{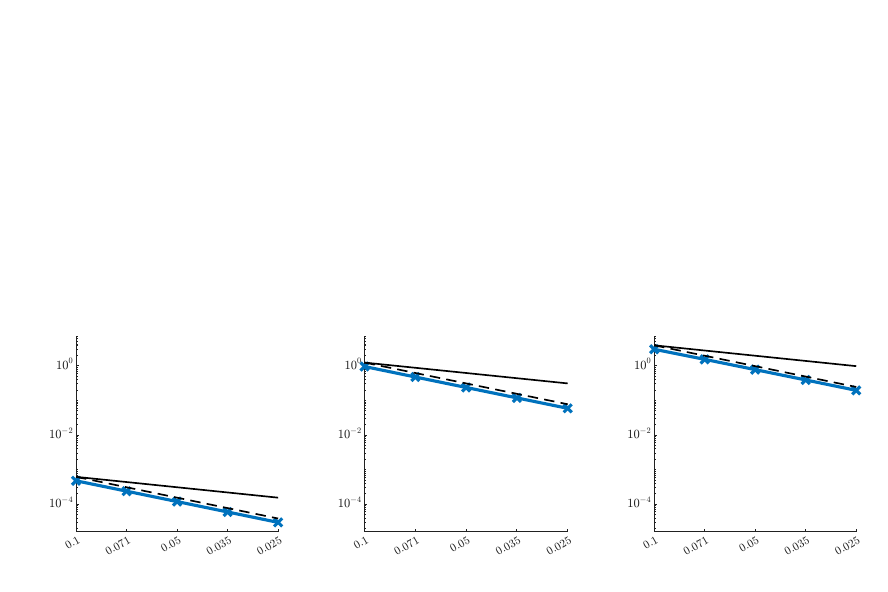}
\end{tabular}};
\path (image.north west) -- (image.north east) 
    coordinate[pos=5/100] (c-1) 
    coordinate[pos=18/100] (c0) 
    coordinate[pos=51/100] (c1)
    coordinate[pos=87/100] (c2);
\path (image.north west) -- (image.south west)
    coordinate[pos=-0/100] (r-1) 
    coordinate[pos=2/100] (r0) 
    coordinate[pos=57/100] (r1);
\path (c0 |- r0) node[font=\small,align=center] {Perturbation in\\ 
\(\beta_{-3}\)};
\path (c1 |- r0) node[font=\small,align=center] {Perturbation in\\ 
\(\beta_{-3}\), \(\beta_{0}\) and \(\beta_{5}\)};
\path (c2 |- r0) node[font=\small,align=center] {Perturbation in\\ 
all \(\beta_{-5}\) to \(\beta_{5}\)}; %\\Expected Value
\path (c0 |- r1) node[font=\small] {Error};
\path (c1 |- r1) node[font=\small] {Error};
\path (c2 |- r1) node[font=\small] {Error};
\end{tikzpicture}
\vspace{-7mm}
\caption{\label{fig:resultsPertVA}% 
\(\varepsilon^{-2}\)-scaled variances under coefficient 
perturbations. The first row displays the variance computed via a 
Gaussian quadrature rule (\legendentry{redRGB}{dashdotted}{\bAsterisk}{1}) 
and those obtained by using the perturbation approach in accordance 
with \eqref{eq:variance} (\legendentry{blueRGB}{dashed}{\bCirc}{1}). 
The second row shows their absolute differences (\legendentry{blueRGB}
{solid}{\bCross}{1}) along with reference lines of order 
\(\mathcal{O}(\varepsilon)\) (\legendentry{blackRGB}{solid}{}{1}) and 
\(\mathcal{O}(\varepsilon^2)\) (\legendentry{blackRGB}{dashed}{}{1}).}
\end{figure}

%======================================================
We consider the (fixed) inclusion $D$ seen in 
Figure~\ref{fig:mesh}. Then, certain coefficients of
the expansion \eqref{eq:pertVec} are perturbed with 
different sizes of $\varepsilon$ and compared to the 
exact expectation
\[
\mathbb{E}_\varepsilon(a_{ijkl}^{\ast}) = \int_\Omega
a_{ijkl}^{\ast}\big(D_\varepsilon[\bs{h}(\omega)]\big)\dInt\mathbb{P}(\omega)
\]
and the exact variance 
\[
\mathbb{V}_\varepsilon(a_{ijkl}^{\ast}) = \int_\Omega
\Big(a_{ijkl}^{\ast}\big(D_\varepsilon[\bs{h}(\omega)]\big)\Big)^2 \dInt\mathbb{P}(\omega)
- \mathbb{E}_\varepsilon(a_{ijkl}^{\ast})^2
\]
of the underlying problem computed by using a high order 
Gaussian quadrature rule. The results of this test can be found 
in Figures~\ref{fig:resultsPertEV} and \ref{fig:resultsPertVA}. 

The results found in Figure~\ref{fig:resultsPertEV} verify the cubic 
error of the perturbation approach with respect to the perturbation 
size $\varepsilon$ as predicted by Theorem~\ref{thm:convergence}
(solid black lines in the bottom row of Figure~\ref{fig:resultsPertEV}).
Indeed, we obersve even a quartic error asymptotics (indicated 
by the dashed black lines) which issues from the fact that the 
third order moment of the uniform distribution vanishes.

Likewise, the results in Figure~\ref{fig:resultsPertVA} verify the 
quartic convergence order of the perturbation approach with respect 
to the perturbation size $\varepsilon$. Since we use a symmetric law, 
this is expected in accordance with Theorem~\ref{thm:convergence}.
We thus conclude that the asymptotic expansions and the 
implementation of the first and second order shape derivatives 
are correct and we next try to compare the model error in
$\varepsilon$ with the stochastic homogenization approach.

%======================================================
\section{Tiling}
\label{sec:tiling}
%======================================================
In stochastic homogenization, one considers in general 
not only a single cell, but a cluster of $T^d$ cells
with $T$ being as large as possible. As extensively 
studied in \cite{GO1,GO2,GO3,KO,PV}, the approximation 
improves the more cells are used in the simulation. We 
investigate this approach in the following in case 
of the shape perturbation analysis. 

%======================================================
\subsection{Setting}
%======================================================
We consider the cluster \(Y_{T}\coloneqq 
[0,T]^d\), decomposed into the $T^d$ unit 
cells \(Y_{\bs{t}}\coloneqq \bs{t} + [0,1]^d\) for 
\(\bs{t}\in\mathbb{T}\coloneqq\big\lbrace 0,\dots,T-1\rbrace^d
\subset \N_0^d\). In a particular cell \(Y_{\bs{t}}\), the 
inclusion is denoted by \(D_{\bs{t}}\coloneqq \bs{t} + D\).
Under the assumption that $D$ is star-shaped with respect 
to the center $\bs{y}_{c}$, the inclusion \(D_{\bs{t}}\) is 
star-shaped with respect to the center \(\bs{t}+\bs{y}_{c}\). 
The set of inclusions in the cluster $Y_T$ is denoted by
$D_T = \bigcup_{\bs{t}\in\mathbb{T}} D_{\bs{t}}$.

Analogously to \eqref{eq:cellprob} and \eqref{eq:effTensEntries}, 
we define the cell-tiling problems
\begin{equation}\label{eq:cellprobT}
%====================================
\begin{aligned}
\div\Big( \bs{A} \tensMatOp \big(\bs{e}_{ij} 
+ \nabla \bs{w}_{ij}^T \big)\Big)&=\bs{0}
&&\quad\text{in $Y_T\setminus\overline{D_T}$},\\
\big(\bs{A} \tensMatOp \nabla\bs{w}_{ij}^T\big)\bs{n} 
&= -\big(\bs{A} \tensMatOp \bs{e}_{ij}\big)\bs{n}
&&\quad\text{on $\partial{D}_T$},
\end{aligned}
\end{equation}
with periodic boundary conditions on $\partial Y_T$
to derive the effective tensor
\begin{equation}\label{eq:effTensEntriesT}
%====================================
a_{ijkl}^{\ast}( D_T ) = \int_{Y_T\setminus\overline{D_T}}
f_T \dInt\bs{y}
\quad\text{with}\quad
f_T\coloneqq \big( \bs{A}\tensMatOp 
\nabla\bs{\phi}_{il}^T(\bs{y}) \big) : \nabla\bs{\phi}_{jk}^T,
\end{equation}
where $\nabla\bs{\phi}_{ij}^T = \bs{e}_{ij} + \nabla\bs{w}_{ij}^T$.
In particular note that $f_T$ is not only $Y_T$-periodic but also 
$Y$-periodic.

\begin{figure}[ht]
\centering
\adjustbox{width=0.4\textwidth}{\begin{tikzpicture}[scale=1]
\squareTWInt{0}{0}{black}{\curveLTwo,\curveLOne,\curveLThree,\curveLFour,\curveLFive,\curveLSix,\curveLSeven,\curveLEight,\curveLNine,\curveLTen,\curveLEleven,\curveLTwelve,\curveLThirteen,\curveLFourteen,\curveLFifteen,\curveLSixteen}
\end{tikzpicture}}
\caption{Shape perturbation in case of a $(4 \times 4)$-tiling of
the microscopic cell $Y\setminus\overline{D}$.}
\label{fig:4x4sample}
\end{figure}
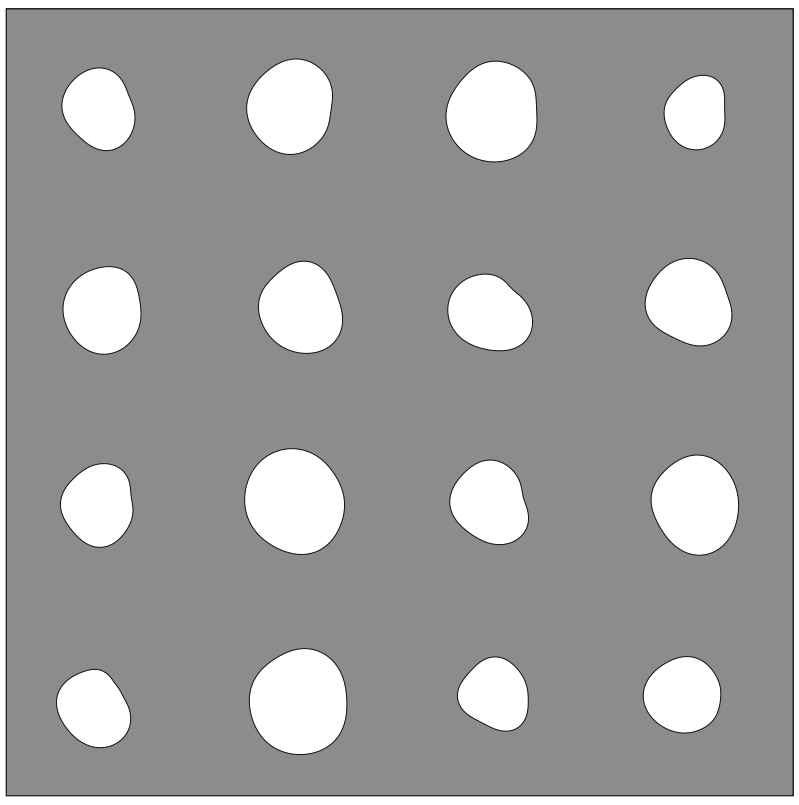

In order to perturb the inclusions, we consider $T^d$ individual 
perturbations $\bs{h}_{\bs{t}}\in\big[C_0^{2,1}(Y)\big]^d$ 
of the unit cell $Y$, which we compose to a perturbation
$\bs{h}\in\big[C_0^{2,1}(Y_T)\big]^d$ of the cluster $Y_T$ 
by setting
\begin{equation}\label{eq:composition}
%==============================================
\bs{h}(\bs{t}+\bs{y})\coloneqq \bs{h}_{\bs{t}}(\bs{y}),\quad \bs{y}\in Y,
\quad \bs{t}\in\mathbb{T},
\end{equation}
compare Figure~\ref{fig:4x4sample}. Provided that
$\varepsilon > 0$ is sufficiently small, we define the perturbed 
inclusions $D_T^\varepsilon\coloneq (\bs{I}+\varepsilon\bs{h})D_T$.
The perturbed inclusions give rise to a perturbed effective tensor
$a_{ijkl}^{\ast}( D_T^\varepsilon )$ via straightforward adaptions 
of \eqref{eq:cellprobT} and \eqref{eq:effTensEntriesT}. Linearization
yields the expansion
\begin{equation}\label{eq:shapeTaylorT}
%==================================================
a_{ijkl}^{\ast}( D_T^\varepsilon ) = a_{ijkl}^{\ast}( D_T )
+ \varepsilon \delta a_{ijkl}^{\ast}( D_T )[\bs{h}] 
+ \frac{\varepsilon^2}{2} \delta a_{ijkl}^{\ast}( D_T )[\bs{h},\bs{h}] 
+ \mathcal{O}(\varepsilon^3),
\end{equation}
where we have
\(
a_{ijkl}^{\ast}( D_T^\varepsilon ) = T^d a_{ijkl}^{\ast}(D)
\)
and
\begin{equation}\label{eq:firstDerivativeT}
%========================================================
\delta a_{ijkl}^{\ast}( D_T )[\bs{h}] = \int_{\partial D_T}
\langle\bs{h},\bs{n}\rangle f_T \dInt o
= \sum_{\bs{t}\in\mathbb{T}} \int_{\partial D}
\langle\bs{h}_{\bs{t}},\bs{n}\rangle f \dInt o
= \sum_{\bs{t}\in\mathbb{T}} \delta a_{ijkl}^{\ast}( D )[\bs{h}_{\bs{t}}]
\end{equation}
due to \eqref{eq:effTensEntriesT} and the $Y$-periodicity 
of $f_T$. Likewise, for the second order shape derivative
we conclude
\begin{equation}\label{eq:2ndDerivativeT}
%========================================================
\begin{aligned}
\delta^{2}a_{ijkl}^{\ast}(D_T)[\bs{h},\bs{h}]
&= \sum_{\bs{t}\in\mathbb{T}} \int_{\partial{D}}
\Big\{\langle\bs{h}_{\bs{t}},\bs{n}\rangle^2\,(\partial_{\bs{n} }+\mathcal{H}) 
+ Z_{\bs{h}_{\bs{t}}}\Big\}f\dInt o\\
&\qquad\qquad-2 \int_{Y_{T} \setminus \overline{D_{T}}} \delta f_T[\bs{h}]\dInt o.
\end{aligned}
\end{equation}
Herein, $\delta f_T[\bs{h}]$ is given by
\[
\delta f_T[\bs{h}] \coloneqq \big( \bs{A}\tensMatOp 
\nabla\delta\bs{\phi}_{il}^T[\bs{h}]\big) : \nabla\delta\bs{\phi}_{jk}^T[\bs{h}],
\]
where for $r,s\in\{1,\dots,d\}$ the local 
shape derivative $\delta \bs{\phi}_{rs}^T = \delta 
\bs{\phi}_{rs}^T[\bs{h}]$ is given in analogy to 
\eqref{eq:shapder} by the boundary value problem 
\begin{equation}\label{eq:localShapeDerT}
%===============================================
\begin{aligned}
\div\big( \bs{A} \tensMatOp \nabla \delta \bs{\phi}_{rs}^T \big) 
&= \bs{0} && \text{in } Y_T \setminus \overline{D_T}, \\ 
\big( \bs{A} \tensMatOp \nabla \delta \bs{\phi}_{rs}^T \big) \bs{n} 
&= \div_{\bs{\tau}} \Big( \langle\bs{h},\bs{n}\rangle
\big( \bs{A}\tensMatOp\nabla\bs{\phi}_{rs}^T\big) \Big) 
&& \text{on } \partial D_T,
\end{aligned}
\end{equation}
with periodic boundary conditions on $\partial Y_T$.
Note that $\delta f_T[\bs{h}]$ is only $Y_T$ periodic 
and {\it not} $Y$-periodic. 

%======================================================
\subsection{Random inclusions}
%======================================================
To compute the expectation and variance of the
effective tensor, we have to take the expectation 
and variance of the random version of the shape 
Taylor expansion \eqref{eq:shapeTaylorT}:
\[
a_{ijkl}^{\ast}\big( D_T^\varepsilon(\omega)\big) = a_{ijkl}^{\ast}( D_T )
+ \varepsilon \delta a_{ijkl}^{\ast}( D_T )[\bs{h}(\omega)] 
+ \frac{\varepsilon^2}{2} \delta a_{ijkl}^{\ast}( D_T )[\bs{h}(\omega),\bs{h}(\omega)] 
+ \mathcal{O}(\varepsilon^3).
\]
If we assume that the random field varies 
independently on each single subdomain $D_{\bs{t}}$, 
being there always of equal distribution, then we 
obtain the following result.

\begin{theorem}\label{thm:tiling}
%============================================= 
Consider the centered random perturbation field 
$\bs{h}_{\bs{0}}\in L^2\big(\Omega;\big[C_0^{2,1}
(Y)\big]^d\big)$ of the cell $Y$ and combine it 
independently to form a random perturbation field 
$\bs{h}\in L^2\big(\Omega^{|\mathbb{T}|};\big[C_0^{2,1}(Y_T)
\big]^d\big)$ on $Y_T$ in accordance with 
\eqref{eq:composition}, this means $\omega = 
(\omega_{\bs{t}})_{\bs{t}\in\mathbb{T}}$ and
$\bs{h}_{\bs{t}}(\omega) = \bs{h}_{\bs{0}}
(\omega_{\bs{t}})$ for all $\bs{t}\in\mathbb{T}$. 
Define for $r,s\in\{1,\ldots,d\}$ the cell-tiling 
problems 
\[
\begin{aligned}
\div\big( \bs{A} \tensMatOp \nabla \delta \bs{\phi}_{rs}^{\bs{0}} \big) 
&= \bs{0} && \text{in } Y_T \setminus \overline{D_T}, \\ 
\big( \bs{A} \tensMatOp \nabla \delta \bs{\phi}_{rs}^{\bs{0}} \big) \bs{n} 
&= \div_{\bs{\tau}} \left( \langle\bs{h}_{\bs{0}},\bs{n}\rangle
\big( \bs{A}\tensMatOp\nabla\bs{\phi}_{rs}^T\big) \right) 
&& \text{on } \partial D_{\bs{0}},\\
\big( \bs{A} \tensMatOp \nabla \delta\bs{\phi}_{rs}^{\bs{0}} \big) \bs{n} 
&= \bs{0} && \text{on } \partial D_T\setminus\partial D_{\bs{0}},
\end{aligned}
\]
with $Y_T$-periodic boundary conditions. Then, we have
\begin{align*}
\mathbb{E}\bigg(\frac{1}{T^d}a_{ijkl}^{\ast}\big( D_T^\varepsilon(\omega)\big)\bigg) 
&= a_{ijkl}^{\ast}( D ) + \frac{\varepsilon^2}{2}
\int_{\partial D}\mathbb{E}\Big\{\langle\bs{h}_{\bs{0}},\bs{n}\rangle^2
\,(\partial_{\bs{n} }+\mathcal{H}) + Z_{\bs{h}_{\bs{0}}}\Big\}f\dInt o\\
&\qquad- \varepsilon^2\int_{Y_{T} \setminus \overline{D_{T}}} \mathbb{E}
\Big(\big(\bs{A}\tensMatOp\nabla\delta\bs{\phi}_{il}^{\bs{0}}\big)
: \nabla\delta\bs{\phi}_{jk}^{\bs{0}}\Big)\dInt\bs{y} 
+ \mathcal{O}(\varepsilon^3)
\end{align*}
and
\[
\mathbb{V}\bigg(\frac{1}{T^d}a_{ijkl}^{\ast}\big( D_T^\varepsilon(\omega)\big)\bigg)
= \frac{1}{T^d}\mathbb{V}\Big(a_{ijkl}^{\ast}\big( D^\varepsilon(\omega)\big)\Big)
 + \mathcal{O}(\varepsilon^3).
\]
Both expansions are fourth order accurate in the 
perturbation size $\varepsilon$ if the third order 
moment of the random field $\bs{h}_{\bs{0}}$ vanishes.
\end{theorem}

\begin{proof}
We first note that $\mathbb{E}\big(\delta a_{ijkl}^{\ast}( D_T )[\bs{h}(\omega)]\big)
= 0$ since with $\bs{h}_{\bs{0}}$ also $\bs{h}$ is centered. Setting moreover 
$\bs{h}^{\bs t}(\bs{t}+\bs{y})\coloneq\bs{h}_{\bs 0}(\bs{y})$ for all $\bs{t}
\in\mathbb{T}$ and using $\bs{h}(\omega) = \sum_{\bs{t}\in\mathbb{T}}\bs{h}^{\bs t}(\omega_{\bs{t}})$, 
\[
\delta f_T[\bs{h}] = \sum_{\bs{t},\bs{t}'\in\mathbb{T}}
\big( \bs{A}\tensMatOp\nabla\delta\bs{\phi}_{il}^T[\bs{h}^{\bs{t}}]\big) 
: \nabla\delta\bs{\phi}_{jk}^T[\bs{h}^{\bs{t}'}].
\]
In case of $\bs{h}$ being a random field, we have
\begin{align*}
\mathbb{E}\big(\delta f_T[\bs{h}]\big)
&= \sum_{\bs{t},\bs{t}'\in\mathbb{T}}\mathbb{E}
\Big(\big(\bs{A}\tensMatOp\nabla\delta\bs{\phi}_{il}^T[\bs{h}^{\bs{t}}]\big) 
: \nabla\delta\bs{\phi}_{jk}^T[\bs{h}^{\bs{t}'}]\Big)\\
&= \sum_{\bs{t}\in\mathbb{T}}\mathbb{E}
\Big(\big(\bs{A}\tensMatOp\nabla\delta\bs{\phi}_{il}^T[\bs{h}^{\bs{t}}]\big) 
: \nabla\delta\bs{\phi}_{jk}^T[\bs{h}^{\bs{t}}]\Big)
\end{align*}
since the cross terms vanish due to independence. We
use next that on each cell $D_{\bs{t}}$ the distribution 
of $\bs{h}^{\bs{t}}$ is the same and that we have $Y_T$
periodicity, which amounts to
\begin{align*}
\mathbb{E}\bigg(\int_{Y_{T} \setminus \overline{D_{T}}} \delta f_T[\bs{h}]\dInt\bs{y}\bigg)
&= T^d \int_{Y_{T} \setminus \overline{D_{T}}} \mathbb{E}
\Big(\big(\bs{A}\tensMatOp\nabla\delta\bs{\phi}_{il}^T[\bs{h}^{\bs{0}}]\big)
: \nabla\delta\bs{\phi}_{jk}^T[\bs{h}^{\bs{0}}]\Big)\dInt\bs{y}.
\end{align*}
In this expression, the local shape derivative 
$\delta\bs{\phi}_{jk}^T[\bs{h}^{\bs{0}}]$, given 
by \eqref{eq:localShapeDerT}, coincides with 
$\delta\bs{\phi}_{jk}^{\bs{0}}$ since $\bs{h}^{\bs{0}}$ 
vanishes on $\partial D_T\setminus\partial D_{\bs{0}}$. 
Hence, in view of \eqref{eq:2ndDerivativeT}, we arrive at
\begin{align*}
\mathbb{E}\Big(a_{ijkl}^{\ast}\big( D_T^\varepsilon(\omega)\big)\Big)
&= T^d a_{ijkl}^{\ast}( D ) + T^d \frac{\varepsilon^2}{2}
\int_{\partial D}\mathbb{E}\Big\{\langle\bs{h}_{\bs{0}},\bs{n}\rangle^2
\,(\partial_{\bs{n} }+\mathcal{H}) + Z_{\bs{h}_{\bs{0}}}\Big\}f\dInt o\\ 
&\qquad+ T^d \int_{Y_{T} \setminus \overline{D_{T}}} \mathbb{E}
\Big(\big(\bs{A}\tensMatOp\nabla\delta\bs{\phi}_{il}^{\bs{0}}\big)
: \nabla\delta\bs{\phi}_{jk}^{\bs{0}}\Big)\dInt\bs{y},
\end{align*}
which is the desired expansion on the expectation.

In view of \eqref{eq:firstDerivativeT}, we 
finally infer
\[
\mathbb{V}\big(a_{ijkl}^{\ast}\big( D_T^\varepsilon(\omega)\big)\big)
= T^d\mathbb{V}\Big(a_{ijkl}^{\ast}\big( D^\varepsilon(\omega)\big)\Big) 
+ \mathcal{O}(\varepsilon^3),
\]
which amounts to the result on the variance.
\end{proof}

We like to emphasize that the numerical cost to compute
the asymptotic expansions of the expectation and the 
variance in case of arbitrary $T > 1$ is basically the same 
as for $T = 1$. The only difference is the computation 
of the local shape derivatives $\delta\bs{\phi}_{rs}^{\bs{0}}
\in\big[H_{\per}^1(Y_T\setminus\overline{D_T})\big]^d$ 
and the respective energy functionals which are given 
on the $T^d$ cells $Y_T\setminus\overline{D_T}$ instead 
of the single cell $Y\setminus\overline{D}$.

%======================================================
\subsection{Numerical validation}
%======================================================
We shall validate the findings of Theorem~\ref{thm:tiling}.
To this end, we compare the asymptotic expansions for
$T = 2,3,4$ with a sampling approach for the respective
stochastic homogenization problem in $d=2$ dimensions.

We employ the expansion \eqref{eq:pertVec} and 
\eqref{eq:FourierCoeffs} for the choice $M = 5$ with
$\beta_0 = 1$ and $\beta_{\pm k} = k^{-2}$ for $k=1,\ldots,5$
and apply quasi-Monte Carlo sampling, see \cite{N} for 
example, which we accelerate by mutlilevel techniques 
in accordance with \cite{BSZ11,HPS13,HmS}. Namely, we 
combine the finite element method with piecewise polynomial 
ansatz functions of degree $p=6$ with interlaced Sobol 
points with interlacing factor $\alpha=3$, see 
\cite{Sobol,kuo2016application} for the details.
This sampling method provides an essentially cubic 
convergence in the number of sampling points, cf.~\cite{Dick}.
Hence, we use \(8192\) samples on the finite element 
level \(\ell=1\), which consists of $64T^2$ triangles, 
\(2048\) samples on the level finite element level 
\(\ell=2\), which consists of $256T^2$ triangles, 
and \(512\) samples on the level finite element 
level \(\ell=3\), which consists of $1024T^2$ 
triangles.

\begin{figure}[ht]
\centering
\begin{tikzpicture}
\node[anchor=south west,inner sep=0] (image) at (0,0) {
\begin{tabular}{@{}c@{}}
\includegraphics[width=\textwidth,trim = 3mm 4.4cm 0mm 0mm, clip]
{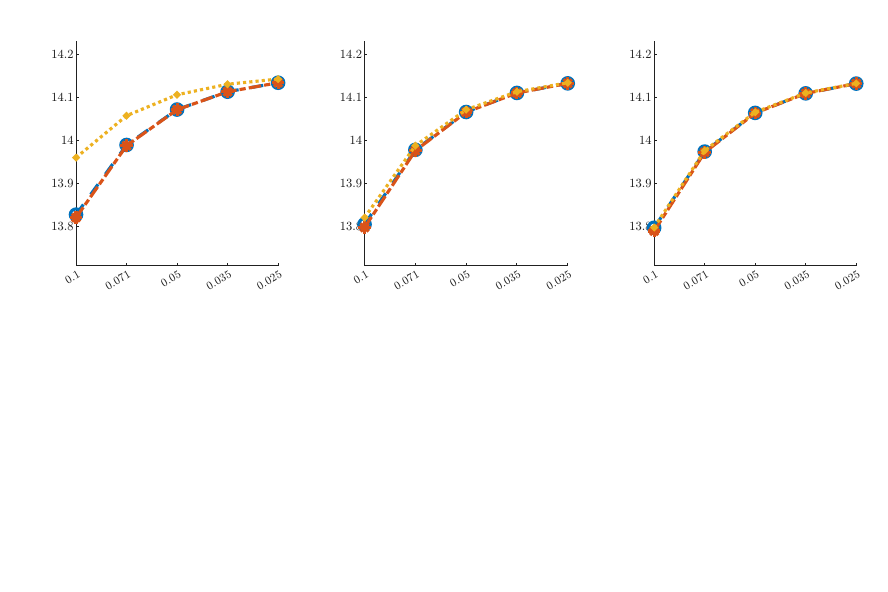} \\[-8mm]
\includegraphics[width=\textwidth,trim = 3mm 5mm 0mm 5.4cm, clip]
{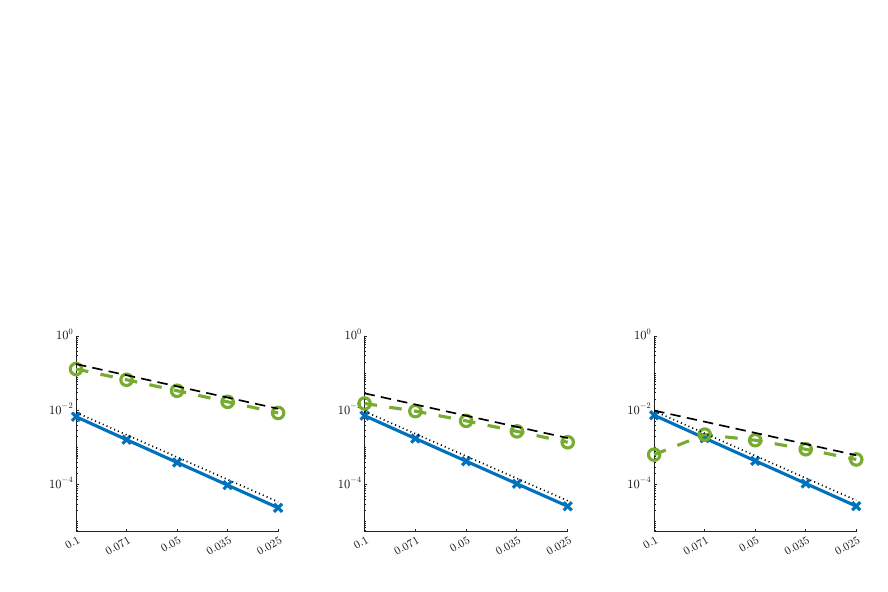}
\end{tabular}};
\path (image.north west) -- (image.north east) 
    coordinate[pos=5/100] (c-1) 
    coordinate[pos=20/100] (c0) 
    coordinate[pos=55/100] (c1)
    coordinate[pos=87/100] (c2);
\path (image.north west) -- (image.south west)
    coordinate[pos=0/100] (r-1) 
    coordinate[pos=10/100] (r0) 
    coordinate[pos=60/100] (r1);
\path (c0 |- r0) node[font=\small,align=center] {$(2\times2)$-Tiling};
\path (c1 |- r0) node[font=\small,align=center] {$(3\times3)$-Tiling};
\path (c2 |- r0) node[font=\small,align=center] {$(4\times4)$-Tiling};
\path (c0 |- r1) node[font=\small] {Error};
\path (c1 |- r1) node[font=\small] {Error};
\path (c2 |- r1) node[font=\small] {Error};
\end{tikzpicture}
\vspace{-7mm}
\caption{\label{fig:resultsPertEVT}%
\(T^{-2}\)-scaled expectation under independent random perturbation 
of all $(2M+1)\cdot T^2$ coefficients of the \(T\times T\) inclusions
\(D\) in the case of a \((T\times T)\)-tiling with \(T=2,3,4\).
The first row displays the expectation computed via the
sampling method (\legendentry{blueRGB}{dashed}{\bCirc}{1}) 
and via the respective perturbation approach in accordance 
with Theorem~\ref{thm:tiling} (\legendentry{redRGB}{dashdotted}
{\bAsterisk}{1}). The expectation of the shape perturbation 
approach in case of a $\big((T-1)\times (T-1)\big)$-tiling 
is indicated by the orange-dotted line (\legendentry{orangeRGB}
{dotted}{\bDotDot}{1}). The second row shows the absolute 
errors of the \((T\times T)\)-tiling case (\legendentry{blueRGB}
{solid}{\bCross}{1}) and of the $\big((T-1)\times (T-1)\big)$-tiling 
case (\legendentry{greenRGB}{dashed}{\bCirc}{1}) along with 
the reference lines of order \(\mathcal{O}(\varepsilon^2)\) 
(\legendentry{blackRGB}{dashed}{}{1}) and \(\mathcal{O}
(\varepsilon^4)\) (\legendentry{blackRGB}{dotted}{}{1}).}
\end{figure}
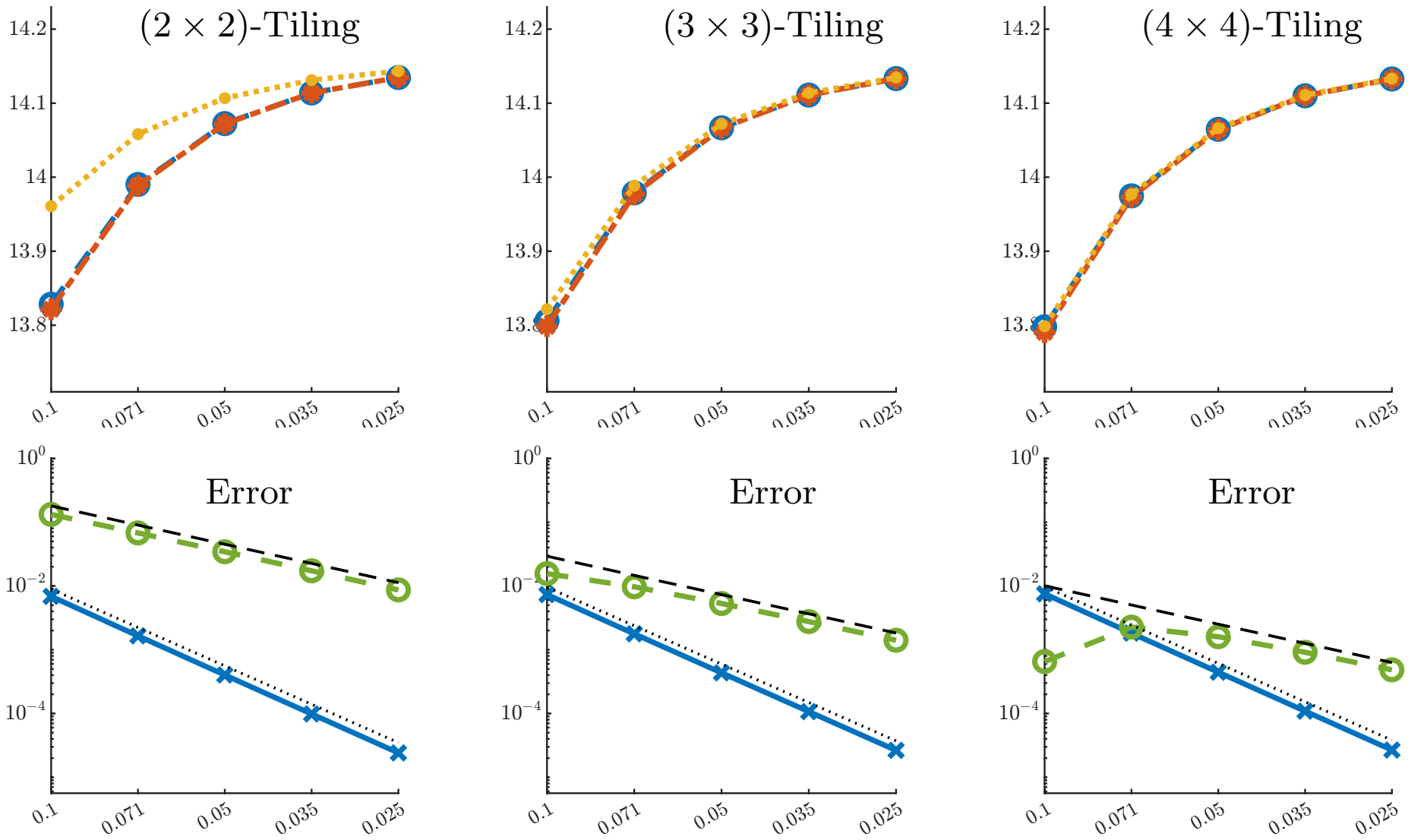

The results of the sampling method and the respective 
perturbation approach in case of the expectation are
found in Figure~\ref{fig:resultsPertEVT}. We observe 
that the approximation of the expectation is fourth 
order accurate in the perturbation size $\varepsilon$
for each $T$ under consideration as predicted by 
Theorem~\ref{thm:tiling} (blue solid lines with 
cross markers). We also figure out that the change 
of the expectation becomes less as $T$ increases, 
especially there is nearly no more change between 
$T = 3$ and $T = 4$, which strongly indicates that 
the expansion for $T = 4$ approximates the underlying 
stochastic homogenization problem with high accuracy. 
We finally infer from the green dashed line with circle 
markers that the approximation error is only of second order 
in the perturbation size $\varepsilon$ when we compare 
the approximation for $T$ to the approximation for $T-1$.

\begin{figure}[ht]
\centering
\begin{tikzpicture}
\node[anchor=south west,inner sep=0] (image) at (0,0) {
\begin{tabular}{@{}c@{}}
\includegraphics[width=\textwidth,trim = 3mm 4.4cm 0mm 0mm, clip]
{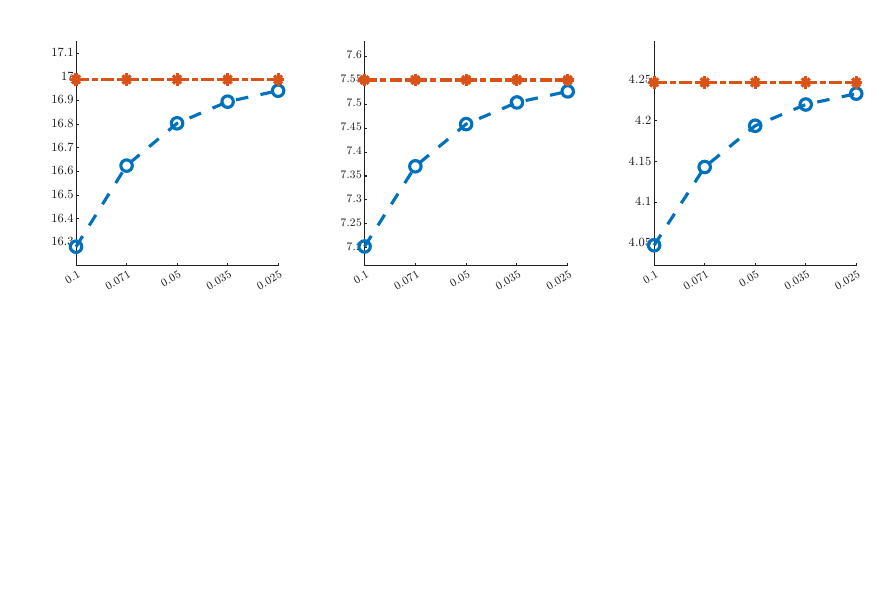} \\[-8mm]
\includegraphics[width=\textwidth,trim = 3mm 5mm 0mm 5.4cm, clip]
{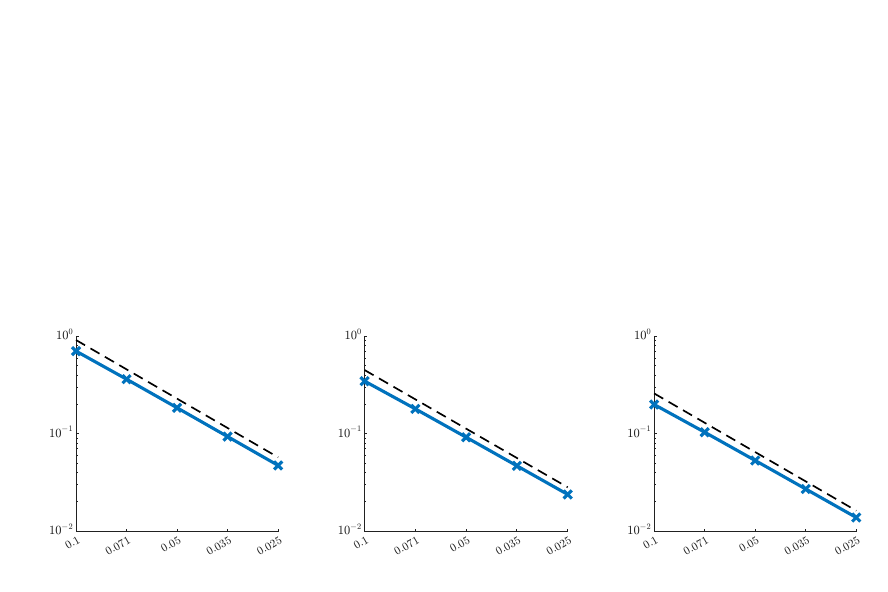}
\end{tabular}};
\path (image.north west) -- (image.north east) 
    coordinate[pos=5/100] (c-1) 
    coordinate[pos=20/100] (c0) 
    coordinate[pos=55/100] (c1)
    coordinate[pos=87/100] (c2);
\path (image.north west) -- (image.south west)
    coordinate[pos=0/100] (r-1) 
    coordinate[pos=8/100] (r0) 
    coordinate[pos=60/100] (r1);
\path (c0 |- r0) node[font=\small,align=center] {$(2\times2)$-Tiling};
\path (c1 |- r0) node[font=\small,align=center] {$(3\times3)$-Tiling};
\path (c2 |- r0) node[font=\small,align=center] {$(4\times4)$-Tiling};
\path (c0 |- r1) node[font=\small] {Error};
\path (c1 |- r1) node[font=\small] {Error};
\path (c2 |- r1) node[font=\small] {Error};
\end{tikzpicture}
\vspace{-7mm}
\caption{\label{fig:resultsPertVAT}% 
\(T^{-4}\cdot\varepsilon^{-2}\)-scaled variances under 
independent random perturbation of all $(2M+1)\cdot T^2$
coefficients of the \(T\times T\) inclusions \(D\) in 
the case of a \((T\times T)\)-tiling with \(T=2,3,4\).
The first row displays the variance computed via the
sampling method (\legendentry{blueRGB}{dashed}{\bCirc}{1}) 
and via the respective perturbation approach in accordance 
with Theorem~\ref{thm:tiling} (\legendentry{redRGB}{dashdotted}
{\bAsterisk}{1}). The second row shows the absolute errors 
of the \((T\times T)\)-tiling case (\legendentry{blueRGB}
{solid}{\bCross}{1}) along with a reference line of order 
\(\mathcal{O}(\varepsilon^2)\) (\legendentry{blackRGB}
{dashed}{}{1}).}
\end{figure}
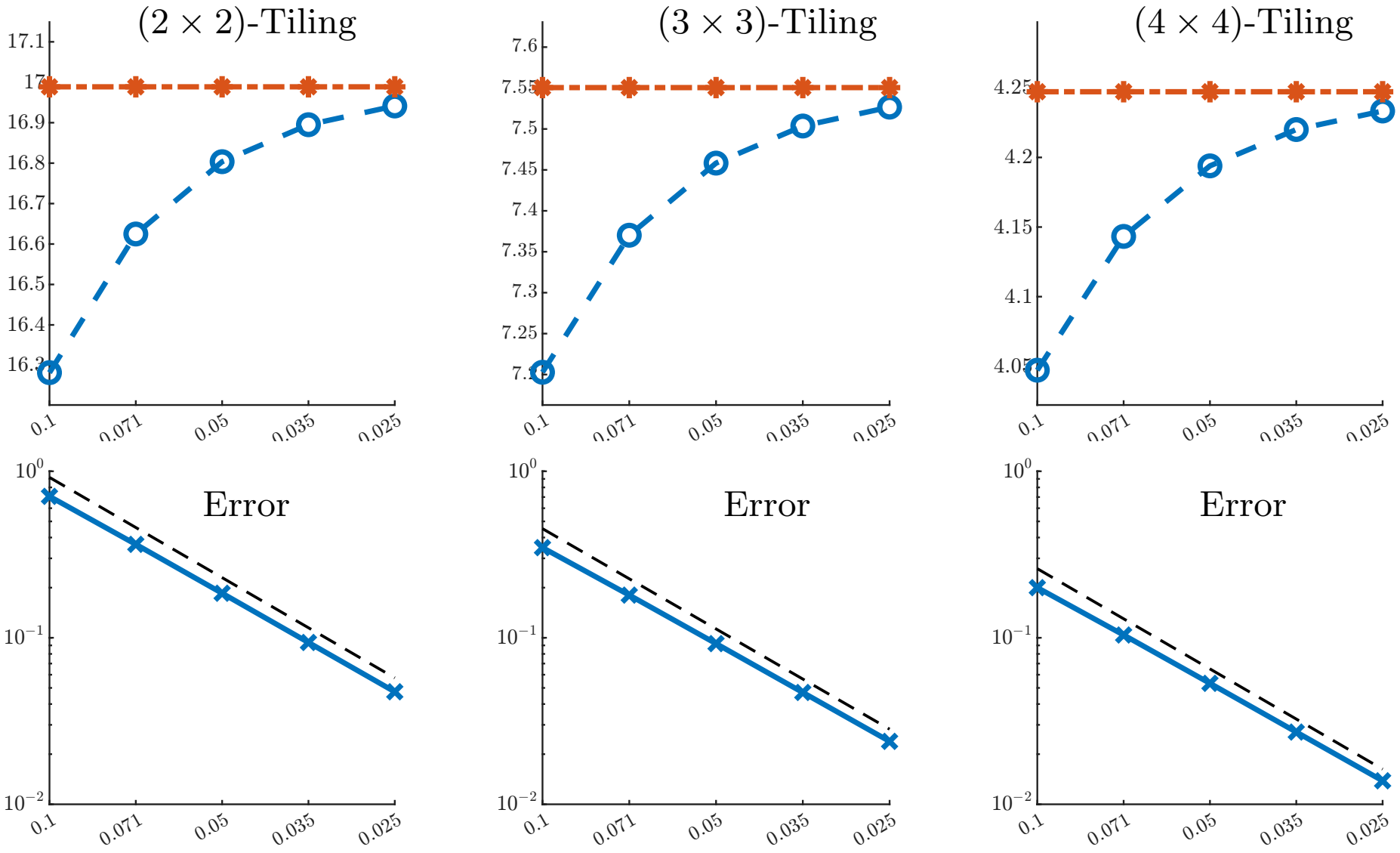

The numerical results of the comparison between the 
sampling method and the respective perturbation approach in 
case of the variance are found in Figure~\ref{fig:resultsPertVAT}.
The $\varepsilon^2$-scaled variance is approximated with relative 
accuracy of order $\mathcal{O}(\varepsilon^2)$ as predicted by 
Theorem~\ref{thm:tiling}, which is validated by the blue solid 
line with cross markers in the second row that has indeed the 
predicted slope. We also observe that the variance tends to 0 
as $T$ increases, which is consistent to the findings from 
stochastic homogenization theory. In fact, \cite[Eq.~(2.11)]{DGO}
provides estimates for the expectation and the variance 
of spatial averages for $T\to\infty$ for the setting of 
a discrete random conductance model.

\begin{figure}[ht]
\centering
\begin{tikzpicture}
\node[anchor=south west,inner sep=0] (image) at (0,0) {
\begin{tabular}{@{}p{\textwidth}@{}}
\includegraphics[width=0.32\textwidth]{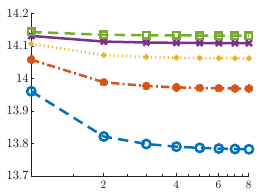}
\includegraphics[width=0.32\textwidth]{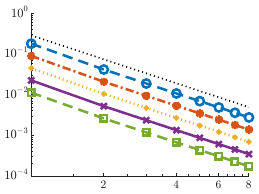}
\includegraphics[width=0.32\textwidth]{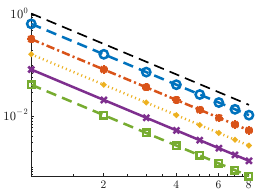}
\end{tabular}};
\path (image.north west) -- (image.north east)
    coordinate[pos=18/100] (c0) 
    coordinate[pos=50/100] (c1)
    coordinate[pos=83/100] (c2);
\path (image.north west) -- (image.south west)
    coordinate[pos=-2/100] (r0);
\path (c0 |- r0) node[font=\small,align=center] {Expectation};
\path (c1 |- r0) node[font=\small,align=center] {Expectation convergence};
\path (c2 |- r0) node[font=\small,align=center] {Variance};
\end{tikzpicture}
\vspace{-7mm}
\caption{\label{fig:resultsPertEWVAmaxT}%
\(T^{-2}\)-scaled expectations on the left, its absolute 
difference with to the ``true'' effective material tensor 
in the middle, and \(T^{-4}\)-scaled variances on the right 
for the values \(T=1,2,\dots,8\) and for
\(\varepsilon=0.100\) (\legendentry{blueRGB}{dashed}{\bCirc}{1}), 
\(\varepsilon=0.071\) (\legendentry{redRGB}{dashdotted}{\bAsterisk}{1}), 
\(\varepsilon=0.050\) (\legendentry{orangeRGB}{dotted}{\bDotDot}{1}), 
\(\varepsilon=0.035\) (\legendentry{violetRGB}{solid}{\bCross}{1}), and 
\(\varepsilon=0.025\) (\legendentry{greenRGB}{dashed}{\bSquare}{1}).
In the middle plot a reference line of order \(\mathcal{O}(T^{-p})\) 
with $p=1.96$ (\legendentry{blackRGB}{dotted}{}{1}) and in the right 
plot of order \(\mathcal{O}(T^{2})\) (\legendentry{blackRGB}{dashed}{}{1}) 
is shown.}
\end{figure}

Transcribing \cite[Eq.~(2.11)]{DGO} 
to our case in continuum elasticity, we expect for 
fixed \(\varepsilon > 0\) the analogous estimates
\begin{equation} \label{eq:asymptotic1}
%================================================
\bigg|\frac{1}{T^d}\mathbb{E}\Big(a_{ijkl}^{\ast}
\big( D_T^\varepsilon(\omega)\big)\Big) 
- a_{ijkl}^{\ast}\bigg|\lesssim T^{-d} \log(T)^d
\end{equation}
with $a_{ijkl}^{\ast}$ being the ``true'' effective 
material tensor and
\begin{equation} \label{eq:asymptotic2}
%================================================
\mathbb{V}\bigg(\frac{1}{T^d}a_{ijkl}^{\ast}
\big( D_T^\varepsilon(\omega)\big)\bigg)
\lesssim T^{-d}.
\end{equation}
Using our expansions from Theorem \ref{thm:tiling},
we observe exactly the asymptotics \eqref{eq:asymptotic1}
for the expectation and \eqref{eq:asymptotic2} for the
variance, see Figure~\ref{fig:resultsPertEWVAmaxT}. Note 
that the exponent $p = 1.96$ of the dotted reference line 
$T^{-p}$ in the middle plot is fitted by a least squares 
method.

%======================================================
\section{Conclusion and outlook}
\label{sct:conclusion}
%======================================================
Conventional approaches to stochastic homogenization
are based on sampling methods, which become computationally 
expensive when dealing with a large number of microscopic 
cells. As a viable alternative, we presented here an 
approach which is based on shape perturbation analysis.
The fundamental ingredient is a second order Taylor 
expansion, which is used to derive asymptotic expansions 
of the expected value and the variance of the effective
tensor. The approach has proven to be very accurate whilst 
keeping the computational cost within reasonable limits. 
Especially, we were able to numerically validate the asymptotic 
rates \eqref{eq:asymptotic1} and \eqref{eq:asymptotic2} for
the convergence of the expectation and the variance 
with respect to the number of cells $T$. Although we 
restricted ourselves to the situation of porous media
with scaffold structure, one can extend our approach 
to composite materials by straightforward modifications.

%======================================================
% Referenzen
%======================================================

\end{document}